\RequirePackage{fix-cm}
\documentclass[final,notitlepage,12pt,reqno,oneside]{amsart}

\usepackage[T1]{fontenc}
\usepackage[utf8]{inputenc}

\usepackage{geometry}
\usepackage{indentfirst}

\usepackage{amsmath,amsthm,amssymb,amsfonts}
\usepackage{mathtools}
\usepackage{bm}
\usepackage{stmaryrd}
\DeclareFontFamily{U}{stmry}{}
\DeclareFontShape{U}{stmry}{m}{n}{<5-6>stmary5<6-7>stmary6<7-8>stmary7<8-9>stmary8<9-10>stmary9<10->stmary10}{}
\SetSymbolFont{stmry}{bold}{U}{stmry}{m}{n}

\usepackage{graphicx}
\usepackage{tikz}
\usepackage{tikz-cd}

\usepackage{enumitem}
\setlist[enumerate,1]{label=(\roman*)}

\usepackage{xcolor}
\definecolor{secondaryColor}{RGB}{0,0,170}
\usepackage{hyperref}
\hypersetup{
  colorlinks=true,
  linkcolor=blue,
  urlcolor=secondaryColor,
  citecolor=secondaryColor,
  linktoc=page,
}

\usepackage[normalem]{ulem}

\ExplSyntaxOn
\AddToHook{package/fontaxes/after}{
    \msg_if_exist:nnT {fontaxes}{unsupported-axis}
        {\msg_redirect_name:nnn {fontaxes}{unsupported-axis}{none}}
}
\ExplSyntaxOff
\usepackage{Baskervaldx}
\usepackage[baskervaldx]{newtxmath}
\usepackage[cal=cm,scr=rsfs,frak=euler]{mathalfa}

\DeclareFontFamily{OT1}{mathc}{}
\DeclareFontShape{OT1}{mathc}{m}{it}{<-> mathc10}{}
\DeclareMathAlphabet{\mathcal}{OT1}{mathc}{m}{it}

\theoremstyle{plain}
\newtheorem{thm}{Theorem}[section]
\newtheorem{lem}[thm]{Lemma}
\newtheorem{prop}[thm]{Proposition}
\newtheorem{cor}[thm]{Corollary}

\theoremstyle{definition}
\newtheorem{df}[thm]{Definition}
\newtheorem{ex}[thm]{Example}

\theoremstyle{remark}
\newtheorem{rem}[thm]{Remark}

\numberwithin{equation}{section}

\newcommand{\ZZ}{\mathbb{Z}}

\newcommand{\CC}{\mathbb{C}}

\newcommand{\FF}{\mathbb{F}}
\newcommand{\GG}{\mathbb{G}}

\newcommand{\TT}{\mathbb{T}}

\newcommand{\dfk}{\mathfrak{d}}
\newcommand{\mfk}{\mathfrak{m}}

\newcommand{\pfk}{\mathfrak{p}}

\newcommand{\qfk}{\mathfrak{q}}

\newcommand{\Pfk}{\mathfrak{P}}
\newcommand{\Qfk}{\mathfrak{Q}}

\newcommand{\Gcal}{\mathcal{G}}
\newcommand{\Hcal}{\mathcal{H}}

\newcommand{\Mcal}{\mathcal{M}}

\newcommand{\Ocal}{\mathcal{O}}
\newcommand{\Pcal}{\mathcal{P}}

\newcommand{\Xcal}{\mathcal{X}}

\newcommand{\Hom}{\operatorname{Hom}}

\newcommand{\End}{\operatorname{End}}
\newcommand{\Aut}{\operatorname{Aut}}
\newcommand{\id}{\operatorname{id}}
\newcommand{\im}{\operatorname{im}}

\newcommand{\Gal}{\operatorname{Gal}}
\newcommand{\GL}{\operatorname{GL}}

\newcommand{\Spec}{\operatorname{Spec}}

\newcommand{\Frac}{\operatorname{Frac}}

\newcommand{\Mat}{\operatorname{Mat}}

\newcommand{\Cent}{\operatorname{Cent}}

\newcommand{\rk}{\operatorname{rank}}
\newcommand{\tr}{\operatorname{tr}}
\newcommand{\Tr}{\operatorname{Tr}}

\newcommand{\Res}{\operatorname{Res}}
\newcommand{\ord}{\operatorname{ord}}

\newcommand{\coker}
{\operatorname{coker}}

\newcommand{\trdeg}{\operatorname{trdeg}}
\newcommand{\Lie}{\operatorname{Lie}}

\newcommand{\ov}{\overline}

\newcommand{\isoto}{\xrightarrow{\sim}}

\newcommand{\inj}{\hookrightarrow}
\newcommand{\sur}{\twoheadrightarrow}

\DeclareMathOperator{\Exp}{Exp}

\let\oldforall\forall
\renewcommand{\forall}{\oldforall \: }
\let\oldexist\exists
\renewcommand{\exists}{\oldexist \: }

\newcommand{\ww}[1]{\underline{#1}}

\allowdisplaybreaks

\newcommand{\ang}[1]{\langle #1 \rangle}

\title[Tensor powers of Drinfeld modules]{On periods of tensor powers of rank one\\ Drinfeld modules}
\author{O\u{g}uz Gezm\.{i}\c{s}}
\address{O\u{g}uz Gezm\.{i}\c{s}\\Department of Mathematics, National Tsing Hua University, Hsinchu City 30042, Taiwan R.O.C.}
\email{gezmis@math.nthu.edu.tw}

\author{Fei-Jun Huang}
\address{Fei-Jun Huang \\Department of Mathematics, National Tsing Hua University, Hsinchu City 30042, Taiwan R.O.C.}
\email{fjhuang@gapp.nthu.edu.tw}

\author{Hung-Chun Tsui}
\address{Hung-Chun Tsui \\Department of Mathematics, National Tsing Hua University, Hsinchu City 30042, Taiwan R.O.C.}
\email{hctsui@gapp.nthu.edu.tw}
\date{December 28, 2026}

\begin{document}
\begin{abstract}
For a smooth projective geometrically
connected curve $X$ over a finite field, let $A$ be the ring of functions on $X$ regular away from a
fixed closed point $\infty$, and  $K$ be its fraction field with a fixed 
algebraic closure $\overline{K}$. For a Drinfeld $A$-module $\rho$ of rank one defined over
$\overline{K}$, we study the periods of its tensor powers and
determine the transcendence degrees of the fields generated over
$\overline{K}$ by their coordinates. We further analyze the fields generated by the hyperderivatives of the special functions associated to $\rho$, determine their
transcendence degrees over $\overline{K}$, and establish an explicit relationship
between these fields and the coordinates of periods of the tensor
powers of $\rho$. As a consequence, we obtain the hypertranscendence of nonzero special functions of $\rho$.

\end{abstract}

\maketitle
\tableofcontents
\section{Introduction}
Let $\mathbb{F}_q$ be the finite field with $q$ elements where $q$ is a power of a prime $p$. Let $X$ be a smooth projective geometrically connected curve over $\FF_q$ and $\infty$ a fixed closed point of $X$ of degree $\mathfrak{d}$. Let $K$ be the function field of $X$. \textit{An admissible coefficient ring} is the ring $A\subset K$ of regular functions away from $\infty$. It is well-known that $A$ is a Dedekind domain. For any nonzero $a\in A$, we define \textit{the degree of $a$} to be
\[
    \deg(a)=\mathfrak{d}\cdot (\text{the order of the pole of $a$ at $\infty$}).
\]
We consider the $\infty$-adic norm $|\cdot|$ given by $|a|=q^{\deg(a)}$ for any nonzero $a\in A$ and naturally extend $|\cdot|$ to elements of $K$. We further let $K_\infty$ be the completion of $K$ with respect to $|\cdot|$ and $\CC_\infty$ be the completion of a fixed algebraic closure of $K_\infty$. We also write $\ov K$ for the algebraic closure of $K$ inside $\CC_\infty$. To make the reader more familiar with our construction, we note that when $X$ is the projective line $\mathbb{P}^1_{\mathbb{F}_q}$ over $\mathbb{F}_q$ and $\infty$ is the point at infinity, then $K$ is the rational function field $\mathbb{F}_q(t)$ and $A$ is the polynomial ring $\mathbb{F}_q[t]$ where $t$ is a variable over $\mathbb{F}_q$. Furthermore, in this setting, $K_\infty$ is given by the formal Laurent series field $\mathbb{F}_q(\!(1/t)\!)$ with coefficients in $\mathbb{F}_q$.

We say that a field $L$ is \textit{an $A$-field} of generic characteristic if there exists an embedding $\ell:A\hookrightarrow L$. In what follows, we consider intermediate fields $K\subset L\subset\ov K$ with $\ell$ being the natural inclusion, called the \textit{characteristic morphism}. For any $B=(b_{ij})\in\Mat_m(L)$ and $\mu\in\ZZ_{\geq0}$, we set $B^{(\mu)}:=(b_{ij}^{q^\mu})\in\Mat_m(L)$. We define the twisted power series ring $\Mat_m(L\{\!\{\tau\}\!\})$ to be the ring of power series in $\tau$ so that
\[
    \tau B=B^{(1)}\tau,\qquad B\in\Mat_m(L).
\]
Furthermore, we let $\Mat_m(L\{\tau\})$ be the ring of polynomials in $\tau$ inside $\Mat_m(L\{\!\{\tau\}\!\})$.

\textit{A Drinfeld $A$-module $\rho$ of rank $r$ over $L$} is an $\mathbb{F}_q$-algebra homomorphism $\rho:A\to L\{\tau\}$ so that for every nonzero $a\in A$,
\[
    \rho_a:=\rho(a)=\ell(a)+a_1\tau+\dots+a_{r\deg(a)}\tau^{r\deg(a)},\qquad a_{r\deg(a)}\neq0.
\]
A morphism (over $L$) from a Drinfeld $A$-module $\rho$ to a Drinfeld $A$-module $\rho'$ is an element $u\in L\{\tau\}$ such that $u\rho_a=\rho'_au$ for all $a\in A$.

In order to motivate our results, we need to step back and first focus on the special case when $X=\mathbb{P}^1_{\mathbb{F}_q}$ and $\infty$ is the point at infinity. In 1986, Anderson \cite{Anderson86} defined the category of $t$-motives which can be seen as an analogue of motives in the sense of Grothendieck. He further generalized the theory of Drinfeld modules and defined the category of Anderson $\mathbb{F}_q[t]$-modules. Moreover, he showed that there is an anti-equivalence between the category of $t$-motives and the category of abelian Anderson $\mathbb{F}_q[t]$-modules. One important feature of his work is that the category of $t$-motives is closed under taking tensor products and hence, via this anti-equivalence, one can consider \textit{the tensor powers} of Drinfeld $\mathbb{F}_q[t]$-modules which were not possible to construct in the original work of Drinfeld \cite{Dri74}.

In what follows, we will be more precise and provide some more details of this construction for a certain Drinfeld $\mathbb{F}_q[t]$-module. In this special case, we take $L=\mathbb{F}_q(t)$
and, for clarity, write $\theta:=\ell(t)=t$. Then we define \textit{the Carlitz module $C$}, a Drinfeld $\mathbb{F}_q[t]$-module of rank one over $L$, given by
\[
    C_t:=\theta+\tau.
\]
There is a rich literature on the comparison of the Carlitz module with the multiplicative group $\mathbb{G}_m$ in the classical setting as well as its crucial role in constructing class fields of $\mathbb{F}_q(t)$ and we refer the reader to excellent sources on this topic \cite{BP20,Goss96,Pap23,Ros02}. On the other hand, a model for the Anderson $\mathbb{F}_q[t]$-module corresponding to the $n$-th tensor power of the $t$-motive of $C$ is given by the $\mathbb{F}_q$-algebra homomorphism $C^{\otimes n}:\mathbb{F}_q[t]\to\Mat_n(L\{\tau\})$ defined as
\[
    C^{\otimes n}(t):=
    \begin{pmatrix}
        \theta&1&&\\
        &\ddots&\ddots&\\
        &&\ddots&1\\
        &&&\theta
    \end{pmatrix}
    +
    \begin{pmatrix}
        0&&&\\
        &\ddots&&\\
        &&\ddots&\\
        1&&&0
    \end{pmatrix}\tau.
\]
There exists an exponential series $\Exp_{C^{\otimes n}}\in\Mat_n(L\{\!\{\tau\}\!\})$ attached to $C^{\otimes n}$ satisfying
\[
    \Exp_{C^{\otimes n}}\partial C^{\otimes n}(t)=C^{\otimes n}(t)\Exp_{C^{\otimes n}},
\]
where $\partial C^{\otimes n}(t)$ denotes the constant coefficient of $C^{\otimes n}(t)$ and the constant coefficient of $\Exp_{C^{\otimes n}}$ is the identity matrix $I_n$.
It induces a surjective and everywhere convergent $\mathbb{F}_q$-linear map $\Exp_{C^{\otimes n}}:\mathbb{C}_\infty^n\to\mathbb{C}_\infty^n$ (see \cite{AT90} for an extensive study of $C^{\otimes n}$ and its relation with \textit{Carlitz-Goss zeta values} which can be seen as a function field analogue of Riemann zeta values). We call non-zero elements in the kernel of $\Exp_{C^{\otimes n}}$ \textit{periods of $C^{\otimes n}$}. In \cite[Thm.~8.1]{Mau18}, Maurischat proved the following theorem on coordinates of periods of $C^{\otimes n}$, which is the main motivation for the work in the present paper.

\begin{thm}[{Maurischat, \cite[Thm.~8.1, Cor.~8.5]{Mau18}}]\label{T:M}
Let $\lambda=(\lambda_1,\dots,\lambda_n)^{\tr}\in\mathbb{C}_\infty^n$ be a period of $C^{\otimes n}$ and set
\[
 \Pcal_n(C):=\ov K(\lambda_1,\ldots,\lambda_n).
 \] 
 Then, writing $n=p^s n_0$ with $s\geq0$ and $p\nmid n_0$, we have 
\[
\trdeg_{\ov K}\Pcal_n(C)=n_0.
\]
\end{thm}

The theory of $t$-motives and Anderson $\mathbb{F}_q[t]$-modules is generalized to any admissible coefficient ring $A$, giving rise to the notions of \textit{effective $A$-motives} and \textit{Anderson $A$-modules}.
In the present paper, we mainly follow the framework of Hartl and Juschka, and we refer the reader to~\cite{HJ2020} for further details. As in the case  $X=\mathbb{P}^1_{\mathbb{F}_q}$ with the usual point at infinity, the category of effective $A$-motives is closed under taking tensor products. Moreover, by \cite[Thm.~3.5]{Hartl19}, there exists an anti-equivalence between the category of effective $A$-motives that are free of finite rank over $L\{\tau\}$ and the category of abelian Anderson $A$-modules with underlying $\FF_q$-vector space schemes isomorphic to powers of $\GG_a$ over $L$. We refer the reader to \S\ref{sec:effective-A-motive} for more details on effective $A$-motives. On the other hand, by an Anderson $A$-module of dimension $d$ over $L$, we mean an $\mathbb{F}_q$-algebra homomorphism $\phi:A\to\Mat_d(L\{\tau\})$ so that for $a\in A$, it is given by
\[
\phi_a:=\phi(a)=A_0+A_1\tau+\cdots+A_s\tau^s,\qquad s\in\ZZ_{\geq0},
\]
where $A_0-\ell(a)I_d$ is a nilpotent matrix. We write $\partial\phi_a:=A_0$ for the constant coefficient of $\phi_a$. As in the case of Anderson $\mathbb{F}_q[t]$-modules, there exists an exponential series  $\Exp_\phi\in\Mat_d(L\{\!\{\tau\}\!\})$ attached to $\phi$, with constant coefficient $I_d$, satisfying
\[
    \Exp_\phi\partial\phi_a=\phi_a\Exp_\phi,\qquad a\in A,
\]
which induces an everywhere convergent $\mathbb{F}_q$-linear map $\Exp_\phi:\CC_\infty^d\to\CC_\infty^d$.
We call the non-zero elements in the kernel of $\Exp_\phi$ \textit{periods of $\phi$}. We say that $\phi$ is uniformizable if $\Exp_\phi$ is surjective.

Recently, research on Drinfeld $A$-modules of rank one has been quite active, especially when $A$ is an admissible coefficient ring corresponding to an elliptic curve over $\mathbb{F}_q$ and $\infty$ is the point at infinity. In this elliptic curve setting, Green and Papanikolas \cite{GP17} studied arithmetic properties of a particular Drinfeld $A$-module $\rho$ of rank one and analyzed its relation with deformations of zeta values. Subsequently, Green \cite{Gre19,Gre22} studied the tensor powers $\rho^{\otimes n}$ of $\rho$, obtained explicit formulas for their periods, and established connections with special values of Goss zeta functions, extending the work in \cite{GP17}. We also mention that in \cite{GND23}, by analyzing the motivic Galois group corresponding to these tensor powers in the sense of Papanikolas \cite{P08}, Green and Ngo Dac obtained algebraic independence results for special values of zeta functions.

In the present paper, our main goal is to develop a method that allows us to study periods of Drinfeld $A$-modules of rank one where $A$ is any admissible coefficient ring.  More precisely, our first main result, which will be restated as Theorem~\ref{thm:main-restated} and Corollary \ref{cor:main-cor} later, generalizes Theorem~\ref{T:M} and it can be stated as follows.

\begin{thm}\label{thm:main}
Let $\rho$ be a Drinfeld $A$-module of rank one defined over $\ov K$ and let $\rho^{\otimes n}$ be any model for the $n$-th tensor power of $\rho$ defined over $\ov K$. Let $\lambda=(\lambda_1,\dots,\lambda_n)^{\tr}\in\mathbb{C}_\infty^n$ be a period of $\rho^{\otimes n}$ and set
\[
 \Pcal_n(\rho):=\ov K(\lambda_1,\ldots,\lambda_n).
 \]
 Then, writing $n=p^s n_0$ with $s\geq0$ and $p\nmid n_0$, we have 
\[
\trdeg_{\ov K}\Pcal_n(\rho)=n_0.
\]
\end{thm}

\begin{rem}
For a general admissible coefficient ring $A$, there is no canonical choice of coordinates for $\rho^{\otimes n}$. For this reason and for the convenience of our proof, we adopt a scheme-theoretic formulation of Anderson $A$-modules in \S\ref{sec:anderson-module}, and give a coordinate-independent construction of $\rho^{\otimes n}$ in \S\ref{sec:effective-A-motive}. The above description of Anderson $A$-modules as certain $\mathbb{F}_q$-algebra homomorphisms are recovered upon fixing a choice of coordinates. As explained in \S\ref{sec:algebraic-independence}, the field $\Pcal_n(\rho)$ is independent of both the model of $\rho^{\otimes n}$ over $\ov{K}$ and the choice of a period. 
\end{rem}

In what follows, we briefly explain the strategy of our proof of Theorem~\ref{thm:main} and how it differs from the method of Maurischat used in the proof of Theorem~\ref{T:M}. To obtain Theorem~\ref{T:M}, Maurischat introduced the notion of prolongations of $t$-motives and made use of a specialization result of Papanikolas (\cite[Thm.~5.2.2]{P08}). 
Combining his analysis with particular formulas for the entries of $\lambda$ in terms of the hyperderivatives of the Anderson--Thakur function  (see \cite{AT90} and \cite[Lem.~8.3]{Mau18}) corresponding to the Carlitz module, he proved Theorem~\ref{T:M}. In the present paper, we use an alternative approach to generalize Theorem~\ref{T:M} to arbitrary admissible coefficient rings. 
The novelty of our method lies in constructing a particular model $\rho^{\otimes n}$ for the $n$-th tensor power of a given Drinfeld $A$-module of rank one so that its last coordinate is the unique \textit{tractable coordinate} (see Proposition~\ref{prop:tractable-jordan} and Corollary~\ref{cor:tractable-line}). We refer the reader to our Example~\ref{ex:elliptic-coordinates} for a precise description of this model when $X$ is an elliptic curve over $\mathbb{F}_q$. The model $\rho^{\otimes n}$ we obtain allows us to explicitly compare the case of an arbitrary admissible coefficient ring with the setting of Maurischat. Once we have such a model, by analyzing the special functions corresponding to $\rho^{\otimes n}$ (see \S\ref{sec:special-function} for more details on special functions), we prove that the last coordinate of any period of $\rho^{\otimes n}$ is transcendental over $\ov K$ (see Theorem~\ref{T:translastcoord}). 
Furthermore, fixing a separating element $t\in A$ and by regarding $\rho^{\otimes n}$ as an Anderson $\mathbb{F}_q[t]$-module via restriction of the $A$-action, we analyze its $\pfk$-adic Galois representation, where $\pfk$ is a finite place of $\FF_q(t)$. 
We prove that this representation has open image in the group of $\FF_q(t)_\pfk$-rational points of the corresponding motivic Galois group if and only if $p$ does not divide $n$. Finally, applying the work of Maurischat and Namoijam \cite[Thm.~5.8]{MN26} to our setting (see Theorem~\ref{thm:MN}), we complete the proof of Theorem~\ref{thm:main} when $p$ does not divide $n$. The general case then follows from the residue formula in Proposition~\ref{prop:period-residue} (see Corollary~\ref{cor:main-cor}). 
In particular, in the setting of Theorem~\ref{thm:main}, the openness of the Galois image is equivalent to the algebraic independence of all coordinates of a nonzero period of $\rho^{\otimes n}$ (see Remark~\ref{rem:pnmid n iff open image iff alg indep}). Thus, in this setting, the openness condition in Theorem~\ref{thm:MN} is also necessary.

We next introduce \textit{hyperderivatives} in our setting. Let $\xi$ be the point of the rigid analytic space $\Xcal:=(\Spec A_{\CC_\infty})^{\mathrm{rig}}$ induced by $\ell$, and let $x$ be a local parameter at the corresponding point of $\Spec A_{\ov K}$ (see \S\ref{sec:special-function} for the details). Under the identification $\Frac(\widehat{\Ocal}_{\Xcal,\xi})\simeq\CC_\infty(\!(x)\!)$, for every $i\geq0$, we define \textit{the $i$-th hyperderivative operator with respect to $x$} to be the $\CC_\infty$-linear map
\[
    \partial_x^{(i)}:\mathbb{C}_{\infty}(\!(x)\!)\longrightarrow \mathbb{C}_{\infty}(\!(x)\!)
\]
given by
\[
    \partial_x^{(i)}\left(\sum_{j=-N}^{\infty}a_jx^j\right)
    =\sum_{j=-N}^{\infty}\binom{j}{i}a_jx^{j-i},
\]
where the binomial coefficients are taken modulo $p$. Fix a choice of coordinate for $\rho$ over $\ov K$ and let $g$ be any nonzero special function of $\rho$ expressed in this coordinate (see \S\ref{sec:special-function} for details on special functions associated to $\rho$). Such a function can be viewed as a generalization of the Anderson--Thakur function to the arbitrary admissible coefficient ring case so that when $\rho$ is the Carlitz module, one may take $g$ to be the Anderson--Thakur function itself. Since $g$ has a simple pole at $\xi$, the function $G:=xg$ is regular at $\xi$. For every $i\geq0$, we put
\[
    \alpha_i:=\partial_x^{(i)}G(\xi)\in \mathbb{C}_{\infty}
\]
and for every $N\geq0$, we define the \emph{$N$-th hyperderivative field} of $\rho$ by
\[
    \Hcal_N(\rho):=\ov K(\alpha_0,\ldots,\alpha_N).
\]
A priori, the values $\alpha_i$ may depend on the choice of the coordinate of $\rho$, the special function $g$, and the local parameter $x$. Nonetheless, in Proposition~\ref{prop:hyperderivative-invariance}, we show that $\Hcal_N(\rho)$ is independent of all these choices.

Combining Theorem~\ref{thm:main} with the residue formula (see Proposition~\ref{prop:period-residue}), we obtain the following
result, which generalizes Maurischat's result
\cite[Thm.~7.2]{Mau18} on hyperderivatives of the Anderson--Thakur
function. It will be restated as Theorem~\ref{thm:hyperderivative-independence}
and Corollary~\ref{cor:hyper}.
\begin{thm}\label{thm:main2}
For every $N\geq0$, we have
\[
    \trdeg_{\ov K}\Hcal_N(\rho)=N+1.
\]
Moreover, for every positive integer $n=p^sn_0$ with $p\nmid n_0$, we have
\[
    \Pcal_n(\rho)=\ov K\left(\alpha_0^n,\left(\frac{\alpha_1}{\alpha_0}\right)^{p^s},\ldots,\left(\frac{\alpha_{n_0-1}}{\alpha_0}\right)^{p^s}\right).
\]
Furthermore, the family $(\partial_x^{(i)}g)_{i\geq0}$ is algebraically independent over $\overline{K}(\!(x)\!)$.
\end{thm}

\begin{rem} In the notation of Theorem~\ref{thm:main2}, the field $\Hcal_{n_0-1}(\rho)$ is a finite extension of $\Pcal_n(\rho)$ of degree $n_0p^{sn_0}$ (see Remark~\ref{rem:hyperderivative-extension}). We expect that this extension admits a natural interpretation in terms of motivic Galois groups, and we plan to investigate this connection in future work.
\end{rem}

\begin{rem}
The key observation underlying the construction of our model is
that, in order to obtain a tractable coordinate, it suffices to
study the induced $A$-action on the Lie algebra of
$\rho^{\otimes n}$, without explicitly constructing an
$L\{\tau\}$-basis of the associated effective $A$-motive,
as was done by Green in the elliptic curve setting
(see \cite[Prop.~3.3 and \S4]{Gre22}).
In fact, as observed by Green in \cite[Rem.~5.1]{Gre22},
in the Carlitz module setting, the element
$t-\theta$ (more precisely, $t\otimes1-1\otimes\theta$) plays three different roles:
it is a local parameter at $\xi$, the shtuka function
associated with the Carlitz module, and an element whose
first $n$ powers, starting from $1$, form an $L\{\tau\}$-basis
of the motive associated to $C^{\otimes n}$.
Our construction adopts the first of these viewpoints.
More precisely, using the successive powers of this local
parameter at $\xi$, we obtain a basis of the dual
of the Lie algebra of $\rho^{\otimes n}$ with the desired
properties (see Lemma~\ref{lem:tractable-local} and
Proposition~\ref{prop:tractable-jordan}).
This observation allows us to carry out the construction
for an arbitrary admissible coefficient ring $A$.
\end{rem}

The organization of the present paper is given as follows.
In \S\ref{sec:preliminaries}, we provide necessary background on
Anderson $A$-modules, effective $A$-motives, Tate modules, special
functions, and motivic Galois groups as well as  their connection with
$\mathfrak{p}$-adic Galois representations. We also establish several useful results on effective $A$-motives
and Anderson $A$-modules, and provide a Tannakian description of
their $\mathfrak{p}$-adic Galois representations (Lemmas~\ref{lem:tensor-tau-free} and
\ref{lem:restriction-of-scalars}, and
Proposition~\ref{prop:galois-image}).
In \S\ref{sec:tractable-coordinate}, we construct a model for 
$\rho^{\otimes n}$ whose last coordinate is the unique tractable
coordinate (Proposition~\ref{prop:tractable-jordan} and
Corollary~\ref{cor:tractable-line}).
In \S\ref{sec:transcendence}, we establish a residue formula for
period coordinates and prove the transcendence of the last
coordinate of any nonzero period of $\rho^{\otimes n}$
(Proposition~\ref{prop:period-residue} and
Theorem~\ref{T:translastcoord}).
In \S\ref{sec:galois-representation}, we analyze the $\pfk$-adic
Galois representation of $\rho^{\otimes n}$ and determine when
its image is open (Proposition~\ref{P:openimage}).
In \S\ref{sec:algebraic-independence}, we complete the proof of
Theorem~\ref{thm:main}.
In \S\ref{sec:hyperderivatives}, we introduce hyperderivatives
in our setting and prove Theorem~\ref{thm:main2}.
Finally, in \S\ref{sec:explicit-formulas}, we describe our choice
of coordinates explicitly and express special functions and
periods in terms of Anderson generating functions.

\section*{Acknowledgments}
The first author acknowledges support by National Science and Technology Council (NSTC) Grant 113-2115-M-007-001-MY3. The second and third authors acknowledge support by NSTC Grant 113-2628-M-007-004.

\section*{AI Disclosure} During the preparation of the present paper, AI tools (OpenAI, GPT-6.1 Sol and GPT-6.2 Sol) were used solely for improving the language and presentation, finding references, and assisting in the formulation of Examples~\ref{ex:elliptic-coordinates}, \ref{ex:hyperelliptic} and~\ref{ex:2}. All ideas for the main results and their proofs were developed independently by the authors. The authors reviewed the AI-generated output, verified its accuracy, and made revisions where appropriate.

\section{Preliminaries}\label{sec:preliminaries}

\subsection{Anderson \texorpdfstring{$A$}{A}-modules}\label{sec:anderson-module}
Recall that $L$ is an intermediate field between $K$ and $\ov K$, and that $\ell:A\inj L$ denotes the natural inclusion. We put $A_L:=A\otimes_{\FF_q}L$ and set
\[
    J_L:=\ker\left(A_L\longrightarrow L,\qquad a\otimes c\longmapsto\ell(a)c\right).
\]

A commutative group scheme over $L$ is called an \emph{$\FF_q$-vector space scheme} (resp. an \emph{$A$-module scheme}) if its functor of points takes values in the category of $\FF_q$-vector spaces (resp. $A$-modules). In particular, we denote by $\GG_a$ the $\FF_q$-vector space scheme over $L$ given by the functor
\[
    \GG_a:\{L\text{-algebras}\}\longrightarrow\{\FF_q\text{-vector spaces}\},\qquad S\longmapsto S.
\]
For an $\FF_q$-vector space scheme $E$ over $L$, its \emph{tangent group scheme} is given by the functor
\[
    \Lie_E:\{L\text{-algebras}\}\longrightarrow\{L\text{-vector spaces}\},\qquad S\longmapsto\ker\left(E(S[\varepsilon])\longrightarrow E(S)\right),
\]
where $S[\varepsilon]:=S[T]/(T^2)$ is the algebra of dual numbers.

For an $A$-module scheme $E$ over $L$, we let
\[
    \phi:A\longrightarrow\End_{\FF_q\text{-vs}/L}(E),\qquad a\longmapsto\phi_a,
\]
denote the $A$-action on $E$, where $\End_{\FF_q\text{-vs}/L}(E)$ is the ring of endomorphisms of $E$ as an $\FF_q$-vector space scheme over $L$. Differentiation induces a ring homomorphism
\[
    \partial\phi:A\longrightarrow\End_{\FF_q\text{-vs}/L}(\Lie_E),\qquad a\longmapsto\partial\phi_a.
\]
We use the same notation for morphisms of schemes over $L$ as well as their induced maps on $L$-valued and $\CC_\infty$-valued points.

\begin{df}\label{def:anderson}
An \emph{Anderson $A$-module} of dimension $d$ over $L$ is an $A$-module scheme $(E,\phi)$ over $L$ satisfying the following.
\begin{enumerate}
    \item $E$ is isomorphic to $\GG_a^d$ as an $\FF_q$-vector space scheme over $L$.
    \item $(\partial\phi_a-\ell(a)\id)^d=0$ as an endomorphism of $\Lie_E(L)$ for every $a\in A$.
\end{enumerate}
A morphism of Anderson $A$-modules over $L$ is a morphism of $A$-module schemes over $L$.  For two Anderson $A$-modules $E$ and $E'$ over $L$, we denote by $\Hom_A(E,E')$ the set of all morphisms from $E$ to $E'$ and write $\End_A(E) := \Hom_A(E,E)$.
An \emph{Anderson $A$-submodule} of $E$ is a closed $A$-module subscheme of $E$ which is itself an Anderson $A$-module over $L$ with the induced $A$-action. Throughout the present paper, we will also write $E$ for $(E,\phi)$ when the $A$-action is clear from the context. \end{df}

Let $(E,\phi)$ be an Anderson $A$-module of dimension $d$ over $L$. Note that $\Lie_E(L)$ has a natural $A_L$-module structure given by
\[
    (a\otimes c)z:=c\partial\phi_a(z),\qquad a\in A,\ c\in L,\ z\in\Lie_E(L).
\]

To describe the actions of $\phi$ and $\partial\phi$ explicitly, we consider a \emph{choice of coordinates} for $E$, by which we mean an isomorphism
\[
    \kappa:E\isoto\GG_a^d
\]
of $\FF_q$-vector space schemes over $L$. Recall that $L\{\tau\}$ denotes the skew polynomial ring with $\tau c=c^q\tau$ for $c\in L$, where $\tau$ corresponds to the $q$-power endomorphism of $\GG_a$. Under the identification
\[
    \End_{\FF_q\text{-vs}/L}(\GG_a^d)\simeq\Mat_d(L\{\tau\}),
\]
we write
\[
    [\phi_a]_\kappa:=\kappa\circ\phi_a\circ\kappa^{-1}=\sum_{i=0}^{s}B_i(a)\tau^i,\qquad B_i(a)\in\Mat_d(L).
\]
Identifying $\Lie_{\GG_a^d}$ with $\GG_a^d$, the differential of $\kappa$ induces an isomorphism
\[
    d\kappa:\Lie_E\isoto\GG_a^d.
\]
For each $1\leq j\leq d$, we denote by $\kappa_j:=\operatorname{pr}_j\circ\kappa$ the $j$-th component of $\kappa$, where $\operatorname{pr}_j:\GG_a^d\to\GG_a$ is the natural projection. Thus $d\kappa_j=\operatorname{pr}_j\circ d\kappa$ is an element of $\Lie_E(L)^\vee$ on $L$-valued points.
Since the differential of every positive power of $\tau$ is zero, we have
\[
    [\partial\phi_a]_\kappa:=d\kappa\circ\partial\phi_a\circ(d\kappa)^{-1}=B_0(a).
\]

Via the canonical identification
\[
    \CC_\infty\otimes_L\Lie_E(L)\isoto\Lie_E(\CC_\infty),
\]
we regard $\Lie_E(L)$ as an $L$-subspace of $\Lie_E(\CC_\infty)$ and elements of $\Lie_E(L)^\vee$ as $\CC_\infty$-linear forms on $\Lie_E(\CC_\infty)$ by extension of scalars. For $z\in\Lie_E(\CC_\infty)$, we write
\[
    [z]_\kappa:=d\kappa(z)\in\Mat_{d\times1}(\CC_\infty).
\]
We also recall that $E$ admits a unique $\FF_q$-linear exponential map (see \cite[\S2.5.1]{HJ2020})
\[
    \Exp_E:\Lie_E(\CC_\infty)\longrightarrow E(\CC_\infty),
\]
characterized by $d(\Exp_E)_0=\id$ and
\[
    \Exp_E(\partial\phi_a(z))=\phi_a(\Exp_E(z))\qquad\text{for every }a\in A\text{ and }z\in\Lie_E(\CC_\infty)
\]
so that for any choice of coordinates $\kappa:E\isoto\GG_a^d$, the power series
\[
    \Exp_{E,\kappa}:=\kappa\circ\Exp_E\circ(d\kappa)^{-1}
\]
converges everywhere on $\CC_\infty^d$. The kernel
$
    \Lambda_E:=\ker(\Exp_E)
$
 of $\Exp_{E}$ is called the \emph{period lattice} of $E$. It is discrete in $\Lie_E(\CC_\infty)$ and is a finitely generated projective $A$-module under the action induced by $\partial\phi$ (see \cite[Lem.~2.5.4]{HJ2020} and \cite[Lem.~5.3]{Mau24}). We call the nonzero elements of $\Lambda_E$ the \emph{periods} of $E$. We further say that $E$ is \emph{uniformizable} if $\Exp_E$ is surjective. 

For later use, we also mention the following property of morphisms of Anderson $A$-modules.

\begin{lem}\label{lem:faithful-differentiation}
Let $E$ and $E'$ be Anderson $A$-modules over $L$. Then differentiation induces an injective map
\[
    \Hom_A(E,E')\inj\Hom_L(\Lie_E(L),\Lie_{E'}(L)),\qquad u\longmapsto du.
\]
In other words, the functor $E\mapsto\Lie_E(L)$ from the category of Anderson $A$-modules over $L$ to the category of finite-dimensional $L$-vector spaces is faithful.
\end{lem}
\begin{proof}
Let $u\in \Hom_A(E,E')$ be such that $du=0$. 
By the functoriality of exponential maps (see \cite[\S2.5.1]{HJ2020}), we have
\[
    u\circ\Exp_E=\Exp_{E'}\circ du.
\]
Fix choices of coordinates $\kappa:E\isoto\GG_a^d$ and $\kappa':E'\isoto\GG_a^{d'}$ over $L$ and put
\[
    [u]_{\kappa,\kappa'}:=\kappa'\circ u\circ\kappa^{-1}
    \in\Mat_{d'\times d}(L\{\tau\}).
\]
Note, by the above identity, that if $du=0$, then $u\circ\Exp_E=0$. Thus, we have
\[
    [u]_{\kappa,\kappa'}\Exp_{E,\kappa}=0
\]
in $\Mat_{d'\times d}(L\{\!\{\tau\}\!\})$. Since the constant coefficient of $\Exp_{E,\kappa}$ is $I_d$, it is invertible in $\Mat_d(L\{\!\{\tau\}\!\})$. Hence $[u]_{\kappa,\kappa'}=0$, and thus $u=0$.
\end{proof}

\subsection{Effective \texorpdfstring{$A$}{A}-motives}\label{sec:effective-A-motive}
Let $\sigma:A_L\to A_L$ be the endomorphism $a\otimes c\mapsto a\otimes c^q$. For an $A_L$-module $M$, its Frobenius pullback is
\[
    \sigma^*M:=A_L\otimes_{\sigma,A_L}M.
\]
We write $\sigma^*m=1\otimes m$ for $m\in M$ and $\sigma^*f=1\otimes f$ for an $A_L$-linear homomorphism $f$. Thus $\sigma^*(bm)=\sigma(b)\sigma^*m$ for $b\in A_L$.

\begin{df}
An \emph{effective $A$-motive} of rank $r$ and dimension $d$ over $L$ is a pair $(M,\tau_M)$ consisting of a finitely generated projective $A_L$-module $M$ of rank $r$ and an injective $A_L$-linear homomorphism
\[
    \tau_M:\sigma^*M\longrightarrow M
\]
whose cokernel is of dimension $d$ over $L$ and is annihilated by $J_L^d$. A morphism $f:(M,\tau_M)\longrightarrow(N,\tau_N)$ is an $A_L$-linear homomorphism satisfying
\[
    f\circ\tau_M=\tau_N\circ\sigma^*f.
\]
\end{df}

We may also write $M$ for $(M,\tau_M)$ when the Frobenius map is clear from the context. The tensor product of two effective $A$-motives is the effective $A$-motive
\[
    (M,\tau_M)\otimes(N,\tau_N):=(M\otimes_{A_L}N,\tau_M\otimes\tau_N),
\]
where we use the canonical identification $\sigma^*(M\otimes_{A_L}N)\simeq\sigma^*M\otimes_{A_L}\sigma^*N$. Its rank and dimension satisfy (see \cite[(2.3.3)]{HJ2020})
\[
    \rk(M\otimes N)=\rk(M)\rk(N),\qquad \dim(M\otimes N)=\rk(N)\dim(M)+\rk(M)\dim(N).
\]
Each effective $A$-motive $(M,\tau_M)$ over $L$ carries a left $L\{\tau\}$-module structure given by $\tau\cdot m:=\tau_M(\sigma^*m)$. We say that $M$ is \emph{$\tau$-finite} (resp. \emph{$\tau$-free}) if it is finitely generated (resp. free of finite rank) over $L\{\tau\}$. We first establish the following lemma concerning $\tau$-finiteness and $\tau$-freeness.

\begin{lem}\label{lem:tensor-tau-free}
The following hold.
\begin{enumerate}
    \item Every $\tau$-finite effective $A$-motive $M$ over $L$ is $\tau$-free.
    \item If $M$ and $N$ are $\tau$-free effective $A$-motives over $L$, then so is $M\otimes N$.
\end{enumerate}
\end{lem}
\begin{proof}
    To prove (i), we first choose a nonconstant element $t\in A$. Since $A$ is finite free over $\FF_q[t]$, every effective $A$-motive over $L$ is an effective $\FF_q[t]$-motive over $L$ by restriction of scalars. Thus we may assume that $A=\FF_q[t]$. Fix an $L[t]$-basis $m_1,\ldots,m_r$ of $M$ and write
    \[
    \tau m_i=\sum_{j=1}^r a_{ij}m_j,\qquad a_{ij}\in L[t].
    \]
    Let $L[t,\tau]$ be the non-commutative ring subject to the conditions
    \[
    t\tau=\tau t, \ \ \tau c=c^q\tau, \ \ ct=tc, \ \ c\in L.
    \]    
    Consider the natural surjection
    \[
        P:=(L[t,\tau])^r\sur M,\qquad e_i\longmapsto m_i,
    \]
    where $e_1,\ldots,e_r$ is the standard basis of $P$.
    Let $V$ denote the kernel of this map. By comparing $\tau$-degrees, we see that $V$ is free over $L[t,\tau]$ with basis
    \[
        f_i:=\tau e_i-\sum_{j=1}^r a_{ij}e_j,\qquad 1\leq i\leq r.
    \]
    In particular, the elements $t^jf_i$ for $1\leq i\leq r$ and $j\geq0$ form an $L\{\tau\}$-basis of $V$. Thus, for every $n\geq1$, we have a decomposition
    \[
        V=V_{<n}\oplus t^nV,\qquad
        V_{<n}:=\bigoplus_{i=1}^r\bigoplus_{j=0}^{n-1}L\{\tau\}t^jf_i.
    \]
    On the other hand, since $M$ is $\tau$-finite, there exists a finitely generated $L\{\tau\}$-submodule $W$ of $P$ such that
    \[
        P=W+V=W+(V_{<n}+t^nV)=(W+V_{<n})+t^nV.
    \]
    Since $L\{\tau\}$ is a left principal ideal domain and hence left Noetherian (see, e.g., \cite[Cor.~3.1.15]{Pap23}), $W\cap V$ is finitely generated over $L\{\tau\}$. Thus, for sufficiently large $n$, we have $W\cap V\subset V_{<n}$, which implies that the last sum is direct. In particular, we have
    \[
        t^nP=\left((W+V_{<n})\cap t^nP\right)\oplus t^nV.
    \]
    Since multiplication by $t^n$ induces an $L\{\tau\}$-linear isomorphism $P\isoto t^nP$ sending $V$ onto $t^nV$, there exists an $L\{\tau\}$-submodule $Z$ of $P$ such that
    \[
        P=Z\oplus V.
    \]
    Since $L\{\tau\}$ is a left principal ideal domain and $P$ is free over $L\{\tau\}$, its submodule $Z$ is also free over $L\{\tau\}$. Hence $M\simeq P/V\simeq Z$ is $\tau$-free.

    We now prove (ii). We regard $M$ and $N$ as effective $\FF_q[t]$-motives over $L$ by restriction of scalars as above. By \cite[Prop.~6]{Tae20} and \cite[Prop.~5.2.2]{Tae09}, the tensor product $M\otimes_{L[t]}N$ is $\tau$-finite. The natural surjection
    \[
        M\otimes_{L[t]}N\sur M\otimes_{A_L}N
    \]
    implies that $M\otimes_{A_L}N$ is also $\tau$-finite. Hence the assertion follows from (i).
\end{proof}

Next, we describe the correspondence between abelian Anderson $A$-modules and $\tau$-free effective $A$-motives. For an Anderson $A$-module $(E,\phi)$ of dimension $d$ over $L$, put
\[
    M(E):=\Hom_{\FF_q\text{-vs}/L}(E,\GG_a),\qquad (a\otimes c)m:=c(m\circ\phi_a).
\]
Observe that $M(E)$ is a free $L\{\tau\}$-module of rank $d$. We say that $E$ is \emph{abelian} if $M(E)$ is a finitely generated projective $A_L$-module. The rank of $M(E)$ as a projective $A_L$-module is called the \emph{rank} of $E$. Composition with the $q$-th power endomorphism of $\GG_a$ induces an $A_L$-linear homomorphism
\[
    \tau_{M(E)}:\sigma^*M(E)\longrightarrow M(E),\qquad \sigma^*m\longmapsto\tau\circ m.
\]
For an abelian Anderson $A$-module $E$, the pair $(M(E),\tau_{M(E)})$ forms a $\tau$-free effective $A$-motive of the same rank and dimension as $E$. By \cite[Thm.~3.5]{Hartl19}, this construction gives a contravariant equivalence between abelian Anderson $A$-modules over $L$ (in the sense of Definition~\ref{def:anderson}) and $\tau$-free effective $A$-motives over $L$. The inverse sends $(M,\tau_M)$ to the $A$-module scheme $E_M$ given by
\[
    E_M(S):=\Hom_{L\{\tau\}}(M,S),\qquad (\phi_a f)(m):=f((a\otimes1)m),
\]
for every $L$-algebra $S$, where $\tau$ acts on $S$ by $s\mapsto s^q$. Moreover, differentiation induces a canonical isomorphism
\begin{equation}\label{eq:cotangent}
    \beta_E:\coker(\tau_{M(E)})\isoto\Lie_E(L)^\vee,\qquad [m]\longmapsto dm_0.
\end{equation}
Here $dm_0$ denotes the differential of $m:E\to\GG_a$ at the origin, viewed as an element of $\Lie_E(L)^\vee$ via the canonical identification $\Lie_{\GG_a}(L)=L$. More explicitly, for any choice of coordinates $\kappa:E\isoto\GG_a^d$ over $L$, if
\[
    m=\left(\sum_{i=0}^{s}B_i\tau^i\right)\circ\kappa,\qquad B_i\in\Mat_{1\times d}(L),
\]
then we have
\[
    dm_0=B_0d\kappa.
\]
This isomorphism is $A_L$-equivariant with respect to the dual action on $\Lie_E(L)^\vee$ induced by the $A_L$-action on $\Lie_E(L)$, namely
\[
    (a\otimes c)\omega:=c\omega\circ\partial\phi_a,\qquad a\in A,\ c\in L,\ \omega\in\Lie_E(L)^\vee.
\]

In what follows, we primarily focus on effective $A$-motives corresponding to Drinfeld $A$-modules.  Let $\rho$ be a Drinfeld $A$-module of rank one over $L$ and let $M_\rho:=M(\rho)$ be its associated effective $A$-motive. By \cite[Thm. 3.9]{Hartl19}, we know that $M_{\rho}$ is of rank one and dimension one. For each $n\geq1$, we consider the $n$-th tensor power $(M_\rho^{\otimes n},\tau_{M_\rho}^{\otimes n})$ of $M_{\rho}$. Here, we recall that  the tensor products are taken over $A_L$. Thus, by Lemma~\ref{lem:tensor-tau-free}(ii), $(M_\rho^{\otimes n},\tau_{M_\rho}^{\otimes n})$ is a $\tau$-free effective $A$-motive of rank one and dimension $n$ over $L$. Hence we can construct  \textit{the $n$-th tensor power of $\rho$}, denoted by $\rho^{\otimes n}$, which is defined to be the abelian Anderson $A$-module over $L$ corresponding to $(M_\rho^{\otimes n},\tau_{M_\rho}^{\otimes n})$ under the above anti-equivalence. Thus
\[
    M(\rho^{\otimes n})\simeq M_\rho^{\otimes n}.
\]
Note that $\rho^{\otimes n}$ is of rank one and dimension $n$. We use $\rho^{\otimes n}$ to denote both its underlying $\FF_q$-vector space scheme and its $A$-action. In particular, for $a\in A$, we write $\rho_a^{\otimes n}$ for the corresponding endomorphism.

Throughout the rest of this paper, unless otherwise stated, we assume that $L$ is a finite extension of $K$ in $\ov K$. We also fix a choice of coordinate $\kappa_\rho:\rho\isoto\GG_a$ over $L$.

\subsection{Special functions}\label{sec:special-function} 
In this subsection, we briefly describe fundamental properties of special functions associated to Anderson $A$-modules. We mainly follow the description in \cite{GM21,GM24} and also refer the reader to \cite{ANDTR17, Fer25,  Gre22, GP17} for more details.

For any element $\alpha\in A\otimes_{\mathbb{F}_q}\mathbb{C}_{\infty}$, we define \textit{the Gauss norm $||\alpha||$ of $\alpha$} to be
\[
    ||\alpha||:=\inf\left(\max_i|v_i|\right),
\]
where the infimum runs over all finite representations of $\alpha=\sum_i a_i\otimes v_i$ with $a_i\in A$ and $v_i\in\CC_\infty$.
We let $\TT_A$ be the completion $A\widehat\otimes_{\FF_q}\CC_\infty$  of $A\otimes_{\mathbb{F}_q}\mathbb{C}_{\infty}$ with respect to the Gauss norm. Let $(E,\phi)$ be Anderson $A$-module over $L$. We further define $\widehat{E_A}$ to be the completion $A\widehat\otimes_{\FF_q}E(\CC_\infty)$ of $A\otimes_{\FF_q}E(\CC_\infty)$ with respect to the topology induced by any choice of coordinates for $E$. The $A$-module of \emph{special functions} of $E$ is
\[
    \operatorname{sf}(E):=\left\{h\in\widehat E_A:\ (a\otimes1)h=(1\otimes\phi_a)h\text{ for every }a\in A\right\}.
\]
The $A$-module structure on $\operatorname{sf}(E)$ is given by
\[
    a\cdot h:=(a\otimes1)h=(1\otimes\phi_a)h.
\]
For any choice of coordinates $\kappa:E\isoto\GG_a^d$ over $L$, we have an isomorphism of $A$-modules (with $A$ acting on $\widehat E_A$ through the first factor)
\[
    1\otimes\kappa:\widehat E_A\isoto\TT_A^d.
\]
We write $[h]_\kappa:=(1\otimes\kappa)(h)$ for any $h\in\widehat E_A$.

For an effective $A$-motive $(M,\tau_M)$ over $L$, put
\[
    M_{\TT_A}:=\TT_A\otimes_{A_L}M.
\]
The $\tau$-action on $M$ extends to $M_{\TT_A}$ by
\[
    \tau\cdot(f\otimes m):=f^{(1)}\otimes\tau_M(\sigma^*m),
\]
where $f\mapsto f^{(1)}$ denotes the continuous endomorphism of $\TT_A$ induced by $a\otimes c\mapsto a\otimes c^q$. We write $f^{(i)}$ for its $i$-fold iterate and apply this notation entrywise to vectors whose entries consist of elements in $\mathbb{T}_{A}$.

The following result of Gazda and Maurischat relates the special functions of an abelian Anderson $A$-module to its associated effective $A$-motive.

\begin{thm}[{\cite[Thm.~3.3]{GM21}}]\label{thm:sf-motive}
Let $E$ be an abelian Anderson $A$-module over $L$ and let $M:=M(E)$. There is a natural isomorphism of $A$-modules
\[
    \operatorname{sf}(E)\isoto\Hom_{\TT_A}^{\tau}(M_{\TT_A},\TT_A),\qquad h\longmapsto f_h,
\]
where $\Hom_{\TT_A}^{\tau}$ denotes the space of $\TT_A$-linear homomorphisms commuting with the $\tau$-actions. More precisely, for any $h\in\operatorname{sf}(E)$ and $m\in M$, we have
\[
    f_h(m)=(1\otimes m)(h),
\]
where $m$ on the left-hand side is viewed as an element of $M_{\TT_A}$ via $m\mapsto1\otimes m$.
\end{thm}

For an effective $A$-motive $(M,\tau_M)$ over $L$, we put
\[
    H_B(M):=(M_{\TT_A})^\tau=\{m\in M_{\TT_A}:\tau\cdot m=m\}.
\]
We say that $M$ is \emph{rigid analytically trivial} if the natural homomorphism
\[
    \TT_A\otimes_A H_B(M)\longrightarrow M_{\TT_A},\qquad f\otimes m\longmapsto fm,
\]
is an isomorphism.

Recall that an abelian Anderson $A$-module $E$ is uniformizable if and only if its associated effective $A$-motive $M(E)$ is rigid analytically trivial (see \cite[Rem.~2.5.31(b)]{HJ2020}). In this case, both $\Lambda_E$ and $H_B(M(E))$ are finitely generated projective $A$-modules of rank $\rk(E)$. Moreover, since the set of elements in $\TT_A$ invariant under the action of $\tau$ is $A$, the isomorphism in Theorem~\ref{thm:sf-motive} induces an isomorphism
\[
    \operatorname{sf}(E)\isoto\Hom_A(H_B(M(E)),A).
\]
In particular, for a uniformizable and abelian Anderson $A$-module $E$, the $A$-module $\operatorname{sf}(E)$ is a finitely generated projective $A$-module of rank being equal to $\rk(E)$.

We next recall the meromorphic continuation of special functions and its relation with the period lattice. Let $\Xcal:=(\Spec A_{\CC_\infty})^{\mathrm{rig}}$ be the rigid analytification of $\Spec A_{\CC_\infty}$ (using the rigid GAGA-functor; see \cite[\S5.4]{Bos14}), and let $\underline{\Xcal}$ be the associated site with respect to the strong Grothendieck topology (see \cite[\S5.1]{Bos14} and \cite[\S3]{GM24}). We denote by $\Ocal_\Xcal$ its structure sheaf. The rigid analytic space $D=\operatorname{Sp}\TT_A$ is an affinoid subdomain of $\Xcal$, with $\Ocal_\Xcal(D)=\TT_A$. Following \cite{GM24}, we denote by $\Mcal_\Xcal$ the sheaf of meromorphic functions on $\underline{\Xcal}$, given by
\[
    \Mcal_\Xcal(U):=Q(\Ocal_\Xcal(U))
\]
for every admissible open subset $U$ of $\Xcal$, where $Q(S)$ denotes the total ring of fractions of $S$.

Let $\xi\in \Xcal$ be the  point corresponding to the maximal ideal
\[
J_{\CC_\infty}:=\ker\left(A_{\CC_\infty}\longrightarrow\CC_\infty,\qquad a\otimes c\longmapsto\ell(a)c\right).
\]
Since $\Xcal$ is a smooth rigid analytic curve, $\Ocal_{\Xcal,\xi}$ is a discrete valuation ring with maximal ideal $\mfk_{\Xcal,\xi}$ and fraction field $\Mcal_{\Xcal,\xi}$. Let $\Omega^1_{A/\FF_q}$ denote the module of K\"ahler differentials of $A$ over $\FF_q$. For a local parameter $x$ at $\xi$, the identification $\widehat{\Ocal}_{\Xcal,\xi}\simeq\CC_\infty[\![x]\!]$ induces an embedding
\[
    \Omega^1_{A/\FF_q}\otimes_A\Mcal_{\Xcal,\xi}\inj\CC_\infty(\!(x)\!)\,dx.
\]
The residue map at $\xi$ is given by
\[
    \Res_\xi:\Omega^1_{A/\FF_q}\otimes_A\Mcal_{\Xcal,\xi}\longrightarrow\CC_\infty,\qquad \sum_{i=-N}^{\infty}c_ix^i\,dx\longmapsto c_{-1},
\]
where we use the Laurent expansion under the above embedding. This map is independent of the choice of $x$. By composing with the natural map from $\Omega^1_{A/\FF_q}\otimes_A\Mcal_\Xcal(\Xcal)$ to $\Omega^1_{A/\FF_q}\otimes_A\Mcal_{\Xcal,\xi}$, we also obtain a map
\[
    \Res_\xi:\Omega^1_{A/\FF_q}\otimes_A\Mcal_\Xcal(\Xcal)\longrightarrow\CC_\infty,
\]
which we denote by the same notation. For simplicity, we write $f\nu$ or $\nu f$ for the element $\nu\otimes f$ in $\Omega^1_{A/\FF_q}\otimes_A\Mcal_\Xcal(\Xcal)$, and use the same convention for germs at $\xi$.

Fix a separating element $t\in A$ and, to ease the notation, put $R:=\FF_q[t]$ and $F:=\FF_q(t)$. The \emph{different ideal} $\dfk_{A/R}$ of $A/R$ is defined by
\[
    \dfk_{A/R}^{-1}:=\{b\in K:\Tr_{K/F}(bA)\subset R\}.
\] 
It is known that, inside $\Omega^1_{K/\FF_q}$, we have
\[
    \Omega^1_{A/\FF_q}=\dfk_{A/R}^{-1}dt.
\] 
Next, we recall the following results of Gazda and Maurischat.

\begin{thm}[{\cite[Prop.~5.4, Thm.~5.5 and Thm.~5.8]{GM24}}]\label{thm:sf-residue} 
Let $(E,\phi)$ be an Anderson $A$-module of dimension $d$ over $L$ and let $\kappa:E\isoto\GG_a^d$ be a choice of coordinates over $L$. Then the following hold.
\begin{enumerate}
    \item For any $h\in\operatorname{sf}(E)$, the entries of $[h]_\kappa$ extend uniquely to elements of $\Mcal_\Xcal(\Xcal)$ with poles of order at most $d$ at $\xi$. Moreover, for every $i\geq1$, each entry of $[h]_\kappa^{(i)}$ admits a meromorphic continuation that is regular at $\xi$.
    \item Taking residues at $\xi$ induces a canonical $A$-linear isomorphism
    \[
        \Res_\xi:\Omega^1_{A/\FF_q}\otimes_A\operatorname{sf}(E)\isoto\Lambda_E
    \]
    satisfying
    \begin{equation}\label{eq:residue-coordinate}
        [\Res_\xi(\nu\otimes h)]_\kappa=\Res_\xi(\nu[h]_\kappa)
    \end{equation}
    for every $\nu\in\Omega^1_{A/\FF_q}$ and $h\in\operatorname{sf}(E)$, where the residue on the right-hand side is taken entrywise after meromorphic continuation.
    \item The isomorphism in (ii) induces an $A$-linear isomorphism
\[
    \delta_t:\dfk_{A/R}\otimes_A\Lambda_E\isoto\operatorname{sf}(E)
\]
so that
\[
    \Res_\xi(dt\otimes\delta_t(a\otimes\lambda))=\partial\phi_a(\lambda)
\]
for every $a\in\dfk_{A/R}$ and $\lambda\in\Lambda_E$.
\end{enumerate}
\end{thm}
We remark that the isomorphism $\delta_t$ in (iii) is the negative of the one constructed in \cite[Thm.~3.11]{GM21}, following the convention of \cite[Rem.~5.6]{GM24}. 

In what follows, we identify the entries of $[h]_\kappa$ and their Frobenius twists with their meromorphic continuations. The residue map is compatible with the canonical isomorphism $\beta_E$ in \eqref{eq:cotangent} in the following sense. Recall that we regard elements of $\Lie_E(L)^\vee$ as
$\CC_\infty$-linear forms on $\Lie_E(\CC_\infty)$
by extension of scalars.

\begin{lem}\label{lem:residue-pairing}
Let $E$ be an abelian Anderson $A$-module over $L$. For any $m\in M(E)$, $\nu\in\Omega^1_{A/\FF_q}$ and $h\in\operatorname{sf}(E)$, we have
\[
    \beta_E([m])\left(\Res_\xi(\nu\otimes h)\right)=\Res_\xi(\nu f_h(m)).
\]
\end{lem}

\begin{proof}
Choose coordinates $\kappa:E\isoto\GG_a^d$ over $L$ and write
\[
    m=\left(\sum_{i=0}^{s}B_i\tau^i\right)\circ\kappa,\qquad B_i\in\Mat_{1\times d}(L).
\]
Then, by \eqref{eq:cotangent} and Theorem~\ref{thm:sf-motive}, we have
\[
    \beta_E([m])=B_0d\kappa,\qquad f_h(m)=\sum_{i=0}^{s}B_i[h]_\kappa^{(i)}.
\]
By \eqref{eq:residue-coordinate} and Theorem~\ref{thm:sf-residue}(i), we obtain
\begin{align*}
    \Res_\xi(\nu f_h(m))=B_0\Res_\xi(\nu[h]_\kappa)=B_0d\kappa\left(\Res_\xi(\nu\otimes h)\right)=\beta_E([m])\left(\Res_\xi(\nu\otimes h)\right),
\end{align*}
as desired.
\end{proof}
\subsection{Tate modules and restriction of scalars}\label{sec:tate-module}

Let $(E,\phi)$ be an Anderson $A$-module of rank $r$ over $L$ and put $G_L := \Gal(\overline{K}/L)$.
For a nonzero prime ideal $\Pfk$ of $A$, we denote by $A_{\Pfk}$ the $\Pfk$-adic completion of $A$ and by $K_{\Pfk}$ its fraction field.
The $\Pfk$-adic Tate module of $E$ is defined to be
\[
T_{\Pfk}(E) := \Hom_A(K_{\Pfk}/A_{\Pfk},E(\overline{K})),
\]
which is a free $A_{\Pfk}$-module of rank $r$ and carries a natural continuous $G_L$-action.
The induced $\Pfk$-adic Galois representation is denoted by
\begin{align}\label{eq:p-adic-Galois-rep}
\varrho_{E,\Pfk}: G_L \longrightarrow \Aut_{A_{\Pfk}}(T_{\Pfk}(E))\simeq \GL_r(A_{\Pfk}),
\end{align}
where the isomorphism $\Aut_{A_{\Pfk}}(T_{\Pfk}(E))\simeq \GL_r(A_{\Pfk})$ is given by some choice of $A_{\Pfk}$-basis for $T_{\Pfk}(E)$.

For an effective $A$-motive $(M,\tau_M)$ over $L$, we put
\[
M_{\overline{K}} := \overline{K}\otimes_L M
\]
and let
\[
M_{\overline{K},\Pfk} := \varprojlim_{i\geq 1} M_{\overline{K}}/\Pfk^iM_{\overline{K}}
\]
be its $\Pfk$-adic completion.
The $\tau$-action on $M$ extends to $M_{\overline{K},\Pfk}$.
We define the $\Pfk$-adic Tate module of $M$ to be
\[
T_{\Pfk}(M) := (M_{\overline{K},\Pfk})^\tau = \{m\in M_{\overline{K},\Pfk}:\tau_M(\sigma^*m)=m\},
\]
where $\tau_M$ denotes also its extension to the completion.
Since $(M,\tau_M)$ is defined over $L$, the $G_L$-action on $M_{\overline{K},\Pfk}$ commutes with the $\tau$-action and hence preserves $T_{\Pfk}(M)$.
The functor $T_{\Pfk}(\cdot)$ is an exact faithful tensor functor from the category of effective $A$-motives over $L$ to the category of free $A_{\Pfk}$-modules of finite rank equipped with a continuous $G_L$-action (see~\cite[(2.3.8)]{HJ2020}; see also \cite{Gaz24,TW1996}).

The Tate module of an abelian Anderson $A$-module and its associated effective $A$-motive are related by the following perfect pairing. We refer the reader to \cite[Prop. 1.8.3]{Anderson86}, \cite[Thm. 6.6]{Hartl19} and \cite[Prop. 2.5.45]{HJ2020} for further details.
\begin{thm}\label{thm-v-adic perfect pairing}
    Let $E$ be an abelian Anderson $A$-module over $L$.
    There is a perfect $A_{\Pfk}$-bilinear and $G_L$-equivariant
    pairing
    \[
        T_{\Pfk}(E)\times T_{\Pfk}(M(E))
        \longrightarrow
        \Hom_{\FF_q}(K_{\Pfk}/A_{\Pfk},\FF_q),
        \qquad
        (f,m)\longmapsto m\circ f,
    \]
    where the target is equipped with the trivial
    $G_L$-action.
\end{thm}

Combining the above pairing with the tensor compatibility of $T_{\Pfk}(\cdot)$, we obtain the following description of the Tate module of $n$-th tensor power of an abelian Anderson $A$-module $E$.

\begin{cor}\label{cor. Tate modules of tensor powers}
    Let $E$ be an abelian Anderson $A$-module over $L$ and $n\geq 1$.
    Then there is an isomorphism of $A_{\Pfk}[G_L]$-modules
    \[
    T_{\Pfk}(E^{\otimes n}) \simeq T_{\Pfk}(E)^{\otimes_{A_{\Pfk}}n},
    \]
    where $E^{\otimes n}$ denotes the abelian Anderson
    $A$-module associated with $M(E)^{\otimes n}$.
\end{cor}
\begin{proof}
    By Lemma~\ref{lem:tensor-tau-free}(ii), $M(E)^{\otimes n}$ is $\tau$-free, so $E^{\otimes n}$ is well-defined. Consider the dual module   $T_\Pfk(M(E))^\vee:=\Hom_{A_\Pfk}(T_\Pfk(M(E)),A_\Pfk)$ of $T_\Pfk(M(E))$. By the residue pairing,
    $\Hom_{\FF_q}(K_\Pfk/A_\Pfk,\FF_q)$ is a free $A_\Pfk$-module of rank one (see \cite[Rem.~2.5.46]{HJ2020}).
    Hence, by Theorem~\ref{thm-v-adic perfect pairing},
    after choosing an $A_\Pfk$-basis of this module, we obtain
    an isomorphism of $A_\Pfk[G_L]$-modules
    \[
        T_\Pfk(E)
        \simeq
       T_\Pfk(M(E))^\vee.
    \]
    Since $T_\Pfk(\cdot)$ is a tensor functor, we obtain
    \begin{align*}
        T_\Pfk(E^{\otimes n})
        &\simeq T_\Pfk(M(E)^{\otimes n})^\vee \simeq
        \left(T_\Pfk(M(E))^{\otimes_{A_\Pfk}n}\right)^\vee \simeq
        \left(T_\Pfk(M(E))^\vee\right)^{\otimes_{A_\Pfk}n} \simeq T_\Pfk(E)^{\otimes_{A_\Pfk}n},
    \end{align*}
    as desired.
\end{proof}

Recall from \S\ref{sec:special-function} that, $R=\FF_q[t]$ and $F=\FF_q(t)$. We next consider the restriction of scalars from $A$ to $R$.  For an Anderson $A$-module $E$ over $L$, we denote by $E|_R$ the Anderson $R$-module obtained by restricting the $A$-action to $R$. For a nonzero prime ideal $\pfk$ of $R$, we denote by $R_\pfk$ the $\pfk$-adic completion of $R$ and by $F_\pfk$ its fraction field.

\begin{lem}\label{lem. Tate module splits}
    Let $E$ be an Anderson $A$-module over $L$.
    For any nonzero prime ideal $\pfk$ of $R$, there is a natural isomorphism of $(A\otimes_R R_{\pfk})[G_L]$-modules
    \[
    T_{\pfk}(E|_R)
    \simeq
    \prod_{\Qfk\mid\pfk}
    T_{\Qfk}(E),
    \]
    where the product ranges over all prime ideals $\Qfk$ of $A$ lying above $\pfk$.
\end{lem}
\begin{proof}
    Note that we have a natural isomorphism
    \begin{align*}
        T_{\pfk}(E|_R)
        = \Hom_R(F_{\pfk}/R_{\pfk},
            E(\overline{K})) 
        \simeq \Hom_A
        \left(
            A\otimes_R(F_{\pfk}/R_{\pfk}),
            E(\overline{K})
        \right),
    \end{align*}
    given by $f\mapsto\widetilde{f}$, where
    \[
        \widetilde{f}(a\otimes x):=\phi_a(f(x)).
    \]
    Since $A$ is finite and flat over $R$, we have
    \[
        A\otimes_R(F_{\pfk}/R_{\pfk})
        \simeq
        \prod_{\Qfk\mid\pfk}
        K_{\Qfk}/A_{\Qfk}.
    \]
    Consequently, we obtain
    \begin{align*}
        \Hom_A
        \left(
            A\otimes_R(F_{\pfk}/R_{\pfk}),
            E(\overline{K})
        \right)\simeq
        \prod_{\Qfk\mid\pfk}
        \Hom_A(K_{\Qfk}/A_{\Qfk},
            E(\overline{K})) =
        \prod_{\Qfk\mid\pfk}
        T_{\Qfk}(E).
    \end{align*}
    These isomorphisms are compatible with the $A\otimes_R R_{\pfk}$-actions and the $G_L$-actions, which completes the proof.
\end{proof}

In addition to the above description of Tate modules, we also record the following useful lemma concerning morphisms under restriction of the $A$-action to $R$. 
To this end, with respect to the fixed separating element $t$, we put $\theta:=\ell(t)$ and $x:=t\otimes1-1\otimes\theta$. Recall the prime ideal $J_{L}$ of $A_L$ defined in \S\ref{sec:anderson-module}. Since $t$ is separating, $x$ is a local parameter of the discrete valuation ring $(A_L)_{J_L}$ (see \cite[Lem.~2.1.3]{HJ2020}). We fix this choice of local parameter throughout the remainder of the paper unless otherwise stated.  Hence, for every $n\geq1$, we have isomorphisms of $L$-algebras
\begin{equation}\label{eq:local-x-algebra}
    A_L/J_L^n\simeq (A_L)_{J_L}/x^n(A_L)_{J_L}\simeq L[x]/(x^n).
\end{equation}

\begin{lem}\label{lem:restriction-of-scalars}
Let $(E,\phi)$ and $(E',\phi')$ be an Anderson $A$-modules over $L$. Then we have 
\[
\Hom_R(E|_R,E'|_R)=\Hom_A(E,E').
\]
In other words, the functor $E\mapsto E|_R$ from the category of Anderson $A$-modules over $L$ to the category of Anderson $R$-modules over $L$ is fully faithful.
\end{lem}
\begin{proof}
Let $N$ be a positive integer. 
By \eqref{eq:local-x-algebra}, for every $a\in A$, there exist $c_i(a) \in L$, $1\le i\le N-1$, such that
\[
a\equiv \sum_{i=0}^{N-1}c_i(a)x^i\pmod{J_L^N}.
\]
Moreover, writing $A=\FF_q[a_1,\ldots,a_n]$ for some $a_i\in A$, we see that $J_L$ is generated by the elements
\[
    a_i\otimes1-1\otimes\ell(a_i),\qquad i=1,\ldots,n.
\]
Since each of these generators acts nilpotently on both $\Lie_E(L)$ and $\Lie_{E'}(L)$, it follows that
\[
    J_L^N\Lie_E(L)=J_L^N\Lie_{E'}(L)=0
\]
for sufficiently large $N$.
Consequently, for every $a\in A$, we have 
\begin{equation}\label{eq:tangent-action-polynomial}
    \partial\phi_a = \sum_{i=0}^{N-1}c_i(a) (\partial\phi_t - \theta\id)^i,\qquad
    \partial\phi'_a= \sum_{i=0}^{N-1}c_i(a) (\partial\phi'_t - \theta\id)^i,
\end{equation}
on $\Lie_E(L)$ and $\Lie_{E'}(L)$, respectively. Let $u \in \Hom_R(E|_R, E'|_R)$.
Then we have
\[
u\circ \phi_t = \phi'_t\circ u.
\]
Taking the differentials of both sides, we obtain $\partial u \circ \partial\phi_t = \partial\phi'_t \circ \partial u$, which implies
\[
\partial u\circ (\partial\phi_t - \theta\id) = (\partial\phi'_t - \theta\id)\circ \partial u.
\]
By~\eqref{eq:tangent-action-polynomial}, we have
\[
\partial u\circ \partial\phi_a = \partial\phi'_a \circ \partial u
\]
for all $a\in A$. By Lemma~\ref{lem:faithful-differentiation}, we obtain
\[
u\circ\phi_a=\phi'_a\circ u
\]
for every $a\in A$. This proves the lemma.
\end{proof}

\begin{rem}\label{rmk:R-sumbodule-is-A-submodule}
Let $H$ be an Anderson $R$-submodule of $E|_{R}$. By \eqref{eq:tangent-action-polynomial}, $\Lie_H(L)$ is stable under $\partial\phi_a$ for every $a\in A$. Then by the functoriality and formal invertibility of exponential maps, as in the proof of Lemma~\ref{lem:faithful-differentiation}, we see that $H$ is also an Anderson $A$-submodule of $E$. 
\end{rem}

\subsection{Motivic Galois groups and \texorpdfstring{$\pfk$}{p}-adic Galois representations}\label{sec:motivic-galois-group} Let $E$ be a uniformizable abelian Anderson $R$-module over $L$ and let $\pfk$ be a nonzero prime ideal of $R$. Our aim is to realize the image of $\varrho_{E,\pfk}$ as a subgroup of the motivic Galois group of $M(E)$ in a way that respects the endomorphisms of $E$. This compatibility will be used in \S\ref{sec:galois-representation} to describe both groups in terms of the $A$-action on $\rho^{\otimes n}|_R$.

For Drinfeld $R$-modules, Chang and Papanikolas showed in \cite[Thm.~3.5.1]{CP2012} that the image of the $\pfk$-adic Galois representation is contained in the group of $F_\pfk$-rational points of the associated motivic Galois group when $\pfk=(t)$. Maurischat extended this result to uniformizable abelian Anderson $R$-modules and arbitrary nonzero prime ideals $\pfk$ in \cite[Thm.~9.10]{Mau24}. From a Tannakian viewpoint, Stalder established a related result for effective $A$-motives by proving the Zariski density of the Galois image in the algebraic monodromy group associated with the $\pfk$-adic fiber functor (\cite[Thm.~1.2(a) and \S7]{Sta10}). For the convenience of the reader, we give a brief proof of the above inclusion in the Tannakian framework of Hartl and Juschka \cite[\S2.3.3]{HJ2020} using the natural comparison between the Betti and $\pfk$-adic realizations of rigid analytically trivial $R$-motives.

Let $R\text{-}\mathrm{Mot}^{I}(L)$ be the category of $R$-motives over $L$ up to isogeny, and let $R\text{-}\mathrm{UMot}^{I}(L)$ be its strictly full subcategory of rigid analytically trivial objects
(see \cite[Def.~2.3.1(c), (e) and Defs.~2.3.17--2.3.18]{HJ2020}).
The latter is a neutral Tannakian category over $F$ with Betti fiber functor $\omega_B$ (see \cite[Thm.~2.3.27]{HJ2020}, \cite[Prop.~2.13]{Gaz24} and \cite[Thm.~3.2.9]{Tae09}).
For an object $M$ of this category, let $\ang{M}$ denote the strictly full Tannakian subcategory generated by $M$. The \emph{motivic Galois group} of $M$ is the affine algebraic group scheme over $F$ given by
\[
    \Gamma_M:=\underline{\Aut}^\otimes(\omega_B|_{\ang{M}})
\]
where $\underline{\Aut}^\otimes$ denotes the functor
of tensor automorphisms. By Tannakian duality (see \cite[Thm.~2.11 and Prop.~2.21(b)]{DM82}), evaluation at $M$ induces a closed immersion
\[
    \Gamma_M\inj\GL_F(\omega_B(M)).
\]

The $\pfk$-adic realization is an exact faithful tensor functor
\[
    \omega_\pfk:R\text{-}\mathrm{Mot}^{I}(L)
    \longrightarrow \operatorname{Rep}^{\mathrm{cont}}_{F_\pfk}(G_L)
\]
with values in finite-dimensional continuous representations of $G_L$ (see \cite[(2.3.8)]{HJ2020}). For a rigid analytically trivial effective $R$-motive $M$, the two realizations are given by
\[
    \omega_B(M)=F\otimes_R H_B(M),\qquad
    \omega_\pfk(M)=F_\pfk\otimes_{R_\pfk}T_\pfk(M).
\]
After forgetting the $G_L$-action, the comparison theorem of Hartl and Juschka \cite[Thm.~2.3.37]{HJ2020} gives an isomorphism of fiber functors on $R\text{-}\mathrm{UMot}^{I}(L)$
\begin{equation}\label{eq:Betti-Tate-comparison}
    c_\pfk:F_\pfk\otimes_F\omega_B\isoto\omega_\pfk.
\end{equation}
For effective $M$, this is induced by the isomorphism
\[
    R_\pfk\otimes_R H_B(M)\isoto T_\pfk(M),\qquad
    a\otimes m\longmapsto (am\bmod \pfk^j)_{j\geq 1}.
\]

Put $V_\pfk(E):=F_\pfk\otimes_{R_\pfk}T_\pfk(E)$.
Recall that the residue pairing with respect to $dt$ induces an isomorphism
\[
    \Hom_{\FF_q}(F_\pfk/R_\pfk,\FF_q)\simeq R_\pfk
\]
of $R_\pfk$-modules (see \cite[Rem.~2.5.46]{HJ2020}).
Thus, by Theorem~\ref{thm-v-adic perfect pairing}, we obtain a perfect
$F_\pfk$-bilinear and $G_L$-equivariant pairing
\begin{equation}\label{eq:perfect-pairing}
    \ang{\cdot,\cdot}_\pfk:
    V_\pfk(E)\times\omega_\pfk(M(E))\longrightarrow F_\pfk.
\end{equation}
Combining this pairing with the comparison isomorphism
\eqref{eq:Betti-Tate-comparison}, we obtain a functorial isomorphism
\begin{equation}\label{eq:dual-Betti-Tate}
    V_\pfk(E)\isoto\omega_\pfk(M(E))^\vee
    \isoto F_\pfk\otimes_F\omega_B(M(E))^\vee.
\end{equation}
By functoriality, for every $u\in\End_R(E)$, the induced
endomorphism of $V_\pfk(E)$ corresponds under
\eqref{eq:dual-Betti-Tate} to
$1\otimes\omega_B(M(u))^\vee$.
Since $\ang{M(E)}=\ang{M(E)^\vee}$ and
$\omega_B(M(E)^\vee)\simeq\omega_B(M(E))^\vee$,
evaluation at $M(E)^\vee$ induces a closed immersion
\[
    \Gamma_{M(E)}\inj\GL_F(\omega_B(M(E))^\vee).
\]
Taking $F_\pfk$-rational points and using
\eqref{eq:dual-Betti-Tate}, we obtain an embedding
\[
    \Gamma_{M(E)}(F_\pfk)
    \inj\GL_{F_\pfk}(V_\pfk(E)).
\]
Moreover, since tensor automorphisms of the Betti fiber
functor commute with all endomorphisms, we have
\[
    \Gamma_{M(E)}(F_\pfk)
    \subset
    \Cent_{\GL_{F_\pfk}(V_\pfk(E))}(\End_R(E)).
\]
Here and throughout, we use $\Cent$ and $\underline{\Cent}$
to denote group-theoretic and scheme-theoretic centralizers, respectively.

\begin{prop}[{cf. \cite[Thm.~3.5.1]{CP2012} and \cite[Thm.~9.10]{Mau24}}]\label{prop:galois-image}
Let $E$ be a uniformizable abelian Anderson $R$-module over $L$. Then for any nonzero prime ideal $\pfk$ of $R$, we have
\[
    \im(\varrho_{E,\pfk})
    \subset
    \Gamma_{M(E)}(F_\pfk)\cap\Aut_{R_\pfk}(T_\pfk(E)).
\]
\end{prop}
\begin{proof}
Since $\omega_\pfk$ is a tensor functor with values in
$\operatorname{Rep}^{\mathrm{cont}}_{F_\pfk}(G_L)$,
the $G_L$-action on the $\pfk$-adic realizations induces
a homomorphism
\[
    G_L\longrightarrow
    \Aut^\otimes(\omega_\pfk|_{\ang{M(E)}}).
\]
Via the comparison isomorphism
\eqref{eq:Betti-Tate-comparison}, we obtain
\[
    \Aut^\otimes(\omega_\pfk|_{\ang{M(E)}})
    \simeq
    \Aut^\otimes((F_\pfk\otimes_F\omega_B)|_{\ang{M(E)}})
    =\Gamma_{M(E)}(F_\pfk).
\]
Evaluating at $M(E)^\vee$, we obtain the natural
$G_L$-action on
\[
    \omega_\pfk(M(E)^\vee)
    \simeq\omega_\pfk(M(E))^\vee
    \simeq V_\pfk(E),
\]
where the last isomorphism is $G_L$-equivariant by
\eqref{eq:perfect-pairing}.
Hence the composite homomorphism
\[
    G_L\longrightarrow\Gamma_{M(E)}(F_\pfk)
    \inj\GL_{F_\pfk}(V_\pfk(E))
\]
coincides with the representation induced by
$\varrho_{E,\pfk}$, which preserves $T_\pfk(E)$.
This proves the desired result.
\end{proof}
\begin{rem}
Let $E$ be as in Proposition~\ref{prop:galois-image} and put
$M:=M(E)$ and $r:=\rk(M)$. We explain how
Proposition~\ref{prop:galois-image} recovers the formulation
of \cite[Thm.~9.10]{Mau24}. Let $\ww{m}=(m_1,\ldots,m_r)^{\tr}$
and $\ww{b}=(b_1,\ldots,b_r)^{\tr}$ be an $R_L$-basis of $M$
and an $R$-basis of $H_B(M)$, respectively. By rigid analytic
triviality, there exists a unique matrix
$\Upsilon\in\GL_r(\TT_R)$ such that
\[
    \ww{b}=\Upsilon\ww{m}.
\]
For any $F$-algebra $S$ and $\alpha\in\Gamma_M(S)$, write
\[
    \alpha(\ww{b})=B_\alpha\ww{b},
    \qquad B_\alpha\in\GL_r(S).
\]
Then the action of $\alpha$ on
$S\otimes_F\omega_B(M)^\vee$ with respect to the dual basis
of $\ww{b}$ is represented by $B_\alpha^{-1}$.
By \cite[Thm.~2.3.37]{HJ2020}, the comparison isomorphism
\eqref{eq:Betti-Tate-comparison} is induced by the natural
embedding (see also \cite[Prop.~2.3]{Mau24})
\[
    \TT_R\inj(R_{\CC_\infty})_\pfk
    :=\varprojlim_n R_{\CC_\infty}/\pfk^nR_{\CC_\infty}.
\]
Thus, by viewing $\Upsilon$ as a matrix over
$(R_{\CC_\infty})_\pfk$ via this embedding, the entries of
$\ww{b}=\Upsilon\ww{m}$ form an $R_\pfk$-basis of $T_\pfk(M)$.
Moreover, since $\Upsilon\in\GL_r((R_{\ov K})_\pfk)$
(see \cite[Thm.~9.6(1)]{Mau24}), for every $\gamma\in G_L$,
we have
\[
    \gamma(\ww{b})
    =\gamma(\Upsilon)\Upsilon^{-1}\ww{b}.
\]
Thus the action of $\gamma$ on $\omega_\pfk(M)^\vee$
with respect to the corresponding dual basis is represented by
\[
    \Upsilon\gamma(\Upsilon)^{-1}.
\]
By \eqref{eq:perfect-pairing}, this is also the matrix
representing $\varrho_{E,\pfk}(\gamma)$ with respect to the
corresponding $R_\pfk$-basis of $T_\pfk(E)$, as in
\cite[Thm.~9.6]{Mau24}.
Finally, putting $\Psi:=\Upsilon^{-1}$ and identifying
$\Gamma_M$ with the difference Galois group $\Gamma_\Psi$
as in \cite[\S9.3]{Mau24}, we have
\[
    B_\alpha^{-1}
    =\Upsilon\alpha(\Upsilon)^{-1}
    =\Psi^{-1}\alpha(\Psi).
\]
Hence the embedding in Proposition~\ref{prop:galois-image}
agrees with the one used in \cite[Thm.~9.10]{Mau24}.
\end{rem}

\section{Tractable coordinates and Galois representations}

\subsection{Tractable coordinates}\label{sec:tractable-coordinate}

Recall that $L$ is a finite extension of $K$ in $\ov K$, $\rho$ is a Drinfeld $A$-module of rank one over $L$ and $\kappa_\rho:\rho\isoto\GG_a$ is a fixed choice of coordinate over $L$. Let
\[
    m:=\kappa_\rho\in M_\rho
\]
and for $n\geq1$, we consider the element $m^{\otimes n}\in M_\rho^{\otimes n}$. Recall that $x=t\otimes1-1\otimes\theta$ and that, by \eqref{eq:local-x-algebra}, the equivalence classes $[1],[x],\ldots,[x^{n-1}]$ form an $L$-basis of $A_L/J_L^n$. We also put
\[
    N_t:=\partial\rho_t^{\otimes n}-\theta\id.
\]

\begin{lem}\label{lem:tractable-local}
There is an isomorphism of $A_L$-modules
\[
    \coker(\tau_{M_\rho}^{\otimes n})\isoto A_L/J_L^n,\qquad [m^{\otimes n}]\longmapsto1.
\]
In particular, if we let $\mathfrak{q}_j:=[x^{j-1}m^{\otimes n}]$ for each $1\leq j\leq n$, then the set $\{\mathfrak{q}_1,\dots,\mathfrak{q}_n\}$ 
forms an $L$-basis of $\coker(\tau_{M_\rho}^{\otimes n})$. Moreover, we have
\[
    x\mathfrak{q}_j=\mathfrak{q}_{j+1}\qquad(1\leq j<n),\qquad x\mathfrak{q}_n=0.
\]
\end{lem}

\begin{proof}
Since $M_\rho$ is projective of rank one over $A_L$, the quotient $M_\rho/J_LM_\rho$ is a one-dimensional $L$-vector space. On the other hand, $\coker(\tau_{M_\rho})$ is also one-dimensional over $L$ and is annihilated by $J_L$. Thus $J_LM_\rho\subset\im(\tau_{M_\rho})$, and the natural surjection
\[
    M_\rho/J_LM_\rho\longrightarrow\coker(\tau_{M_\rho})
\]
is an isomorphism. It follows that
\[
    \im(\tau_{M_\rho})=J_LM_\rho.
\]
Taking the $n$-fold tensor product of $\tau_{M_\rho}$, we obtain
\[
    \im(\tau_{M_\rho}^{\otimes n})=J_L^nM_\rho^{\otimes n},\qquad \coker(\tau_{M_\rho}^{\otimes n})=M_\rho^{\otimes n}/J_L^nM_\rho^{\otimes n}.
\]

Next, by \eqref{eq:cotangent}, the class of $m=\kappa_\rho$ in $\coker(\tau_{M_\rho})$ corresponds to the nonzero linear form $d\kappa_\rho$. Hence its image in $M_\rho/J_LM_\rho$ is nonzero. By Nakayama's lemma, $m$ is a basis of $(M_\rho)_{J_L}$ over $(A_L)_{J_L}$, and consequently $m^{\otimes n}$ is a basis of $(M_\rho^{\otimes n})_{J_L}$ over $(A_L)_{J_L}$. Since $M_\rho^{\otimes n}/J_L^nM_\rho^{\otimes n}$ is annihilated by $J_L^n$, the localization at $J_L$ preserves this quotient. Thus we obtain
\[
\begin{aligned}
    \coker(\tau_{M_\rho}^{\otimes n})
    =M_\rho^{\otimes n}/J_L^nM_\rho^{\otimes n}
    \simeq(M_\rho^{\otimes n})_{J_L}/J_L^n(M_\rho^{\otimes n})_{J_L}
    \simeq(A_L)_{J_L}/J_L^n(A_L)_{J_L}
    \simeq A_L/J_L^n,
\end{aligned}
\]
where the composite isomorphism sends $[m^{\otimes n}]$ to $1$. Under this identification, the classes $\qfk_j$ correspond to the equivalence classes of $1,x,\ldots,x^{n-1}$, respectively. The remaining assertions follow from \eqref{eq:local-x-algebra}.
\end{proof}

Recall the map $\beta_{\rho^{\otimes n}}:\coker(\tau_{M(\rho^{\otimes n})})\isoto\Lie_{\rho^{\otimes n}}(L)^\vee$ introduced in \eqref{eq:cotangent} and for $1\leq j\leq n$, let
\[
    \omega_j:=\beta_{\rho^{\otimes n}}(\mathfrak{q}_j)\in\Lie_{\rho^{\otimes n}}(L)^\vee.
\]
By Lemma~\ref{lem:tractable-local}, these linear forms constitute an $L$-basis of $\Lie_{\rho^{\otimes n}}(L)^\vee$. By the $A_L$-equivariance of $\beta_{\rho^{\otimes n}}$, we have
\[
    \beta_{\rho^{\otimes n}}(x\mathfrak{q})=\beta_{\rho^{\otimes n}}(\mathfrak{q})\circ N_t
\]
for every $\mathfrak{q}\in\coker(\tau_{M_\rho}^{\otimes n})$. Since $x\mathfrak{q}_j=\mathfrak{q}_{j+1}$ for $j<n$ and $x\mathfrak{q}_n=0$, it follows that
\begin{equation}\label{eq:tractable-chain}
    \omega_j\circ N_t=\omega_{j+1}\qquad(1\leq j<n),\qquad \omega_n\circ N_t=0.
\end{equation}

\begin{prop}\label{prop:tractable-jordan}
There is a choice of coordinates $\kappa_n:\rho^{\otimes n}\isoto\GG_a^n$ over $L$ such that
\[
    d(\kappa_n)_j=\omega_j,\qquad 1\leq j\leq n
\]
and
\[
    [\partial\rho_t^{\otimes n}]_{\kappa_n}
    =\theta I_n+J_n(0),\qquad
    J_n(0):=
    \begin{pmatrix}
        0&1&&\\
        &\ddots&\ddots&\\
        &&\ddots&1\\
        &&&0
    \end{pmatrix}.
\]
\end{prop}

\begin{proof}
Choose any coordinate $\eta:\rho^{\otimes n}\isoto\GG_a^n$ over $L$. Since both $(d\eta_1,\ldots,d\eta_n)$  and $(\omega_1,\ldots,\omega_n)$ are bases of $\Lie_{\rho^{\otimes n}}(L)^\vee$, there exists a matrix $P\in\GL_n(L)$ such that
\[
    \begin{pmatrix}
        \omega_1\\
        \vdots\\
        \omega_n
    \end{pmatrix}
    =
    P
    \begin{pmatrix}
        d\eta_1\\
        \vdots\\
        d\eta_n
    \end{pmatrix}.
\]
Set $\kappa_n:=P\circ\eta$, where $P$ is viewed as an automorphism of $\GG_a^n$ over $L$. Then $d(\kappa_n)_j=\omega_j$ for every $1\leq j\leq n$. By \eqref{eq:tractable-chain}, we obtain
\[
    d\kappa_n\circ N_t
    =
    \begin{pmatrix}
        \omega_2\\
        \vdots\\
        \omega_n\\
        0
    \end{pmatrix}
    =J_n(0)d\kappa_n.
\]
Hence $[N_t]_{\kappa_n}=J_n(0)$, as desired.
\end{proof}

\begin{rem}
The choice of coordinates $\kappa_n$ in Proposition~\ref{prop:tractable-jordan} is not unique in general, as it depends on the initial choice of coordinates $\eta$, although its differential $d\kappa_n$ is uniquely determined. We refer the reader to \S\ref{sec:explicit-formulas} for an explicit computation of such coordinates in particular cases.
\end{rem}

We now generalize the notion of tractable coordinates for
Anderson $R$-modules (see \cite[Def.~3.3.1]{CM21}) to Anderson $A$-modules. Let $(E,\phi)$ be an Anderson $A$-module of dimension $d$ over $L$. A linear form $\omega\in\Lie_E(L)^\vee$ is called \emph{tractable} if
\[
    \omega\circ\partial\phi_a=\ell(a)\omega\qquad\text{for every }a\in A.
\]
For a choice of coordinates $\kappa:E\isoto\GG_a^d$, the $j$-th coordinate is called \emph{tractable} if $d\kappa_j$ is tractable.

\begin{cor}\label{cor:tractable-line}
The space of tractable linear forms on $\Lie_{\rho^{\otimes n}}(L)$ is one-dimensional and equals
\[
    L\omega_n=L\,d(\kappa_n)_n.
\]
In particular, the last coordinate in $\kappa_n$ is the unique tractable coordinate. Moreover, for any $z\in\Lie_{\rho^{\otimes n}}(\CC_\infty)$ with $[z]_{\kappa_n}=(z_1,\ldots,z_n)^{\tr}$, we have
\[
    [N_t^{n-1}z]_{\kappa_n}=(z_n,0,\ldots,0)^{\tr}.
\]
\end{cor}

\begin{proof}
For every $a\in A$, we have $a\otimes1-1\otimes\ell(a)\in J_L$. Since $x^{n-1}m^{\otimes n}\in J_L^{n-1}M_\rho^{\otimes n}$ and $\coker(\tau_{M_\rho}^{\otimes n})=M_\rho^{\otimes n}/J_L^nM_\rho^{\otimes n}$, we obtain
\[
    (a\otimes1-1\otimes\ell(a))\mathfrak{q}_n=0.
\]
By the $A_L$-equivariance of $\beta_{\rho^{\otimes n}}$, this implies that
\[
    \omega_n\circ(\partial\rho_a^{\otimes n}-\ell(a)\id)=0.
\]
Thus $\omega_n$ is tractable. Conversely, let $\omega$ be a tractable linear form and write $\omega=\sum_{j=1}^n c_j\omega_j$ with $c_j\in L$. In particular, $\omega\circ N_t=0$, and hence by \eqref{eq:tractable-chain} we obtain
\[
    0=\omega\circ N_t=\sum_{j=1}^{n-1}c_j\omega_{j+1}.
\]
Since $\omega_1,\ldots,\omega_n$ are linearly independent, we have $c_1=\cdots=c_{n-1}=0$. This proves the first assertion. The last assertion follows immediately from Proposition~\ref{prop:tractable-jordan}.
\end{proof}

\begin{rem}
When $\rho^{\otimes n}$ is regarded as an Anderson $R$-module by restricting the $A$-action, Proposition~\ref{prop:tractable-jordan} and Corollary~\ref{cor:tractable-line} show that the notion of tractable coordinates with respect to $\kappa_n$ coincides with that of Maurischat and Namoijam in \cite[\S4.5]{MN26}.
\end{rem}

\subsection{Transcendence of tractable coordinates}\label{sec:transcendence}

We note, by \cite[Thm.~4.6.9]{Goss96}, that every Drinfeld $A$-module is uniformizable. Thus $M_\rho$ is rigid analytically trivial. Since rigid analytic triviality is preserved under tensor products, $M_\rho^{\otimes n}$ is rigid analytically trivial and hence $\rho^{\otimes n}$ is uniformizable. In particular, both $\operatorname{sf}(\rho^{\otimes n})$ and $\Lambda_{\rho^{\otimes n}}$ are finitely generated projective $A$-modules of rank one for every $n\geq1$.

Since $\Lambda_\rho$ is a projective $A$-module, the multiplication map
\[
    \dfk_{A/R}\otimes_A\Lambda_\rho\longrightarrow\Lambda_\rho,\qquad a\otimes\lambda\longmapsto\partial\rho_a(\lambda),
\]
is injective, and we identify $\dfk_{A/R}\otimes_A\Lambda_\rho$ with its image $\dfk_{A/R}\Lambda_\rho$. Fix a nonzero element $\lambda_0\in\dfk_{A/R}\Lambda_\rho$ and let
\[
    \pi_0:=[\lambda_0]_{\kappa_\rho},\qquad h_{\lambda_0}:=\delta_t(\lambda_0)\in\operatorname{sf}(\rho).
\]
We write
\[
    g_{\pi_0}:=[h_{\lambda_0}]_{\kappa_\rho}\in\TT_A.
\]
By \eqref{eq:residue-coordinate} and Theorem~\ref{thm:sf-residue}(iii), we have
\begin{equation}\label{eq:sf-residue}
    \Res_\xi(g_{\pi_0}\,dt)=[\Res_\xi(dt\otimes h_{\lambda_0})]_{\kappa_\rho}=[\lambda_0]_{\kappa_\rho}=\pi_0.
\end{equation}

Recall the rigid analytification $\Xcal$ of $\Spec A_{\CC_\infty}$, the point $\xi\in\Xcal$, the structure sheaf $\Ocal_\Xcal$ as well as the discrete valuation ring $\Ocal_{\Xcal,\xi}$ and its fraction field $\Mcal_{\Xcal,\xi}$ described in \S\ref{sec:special-function}. Recall also that $x=t\otimes1-1\otimes\theta$. Since $J_{\CC_\infty}=J_LA_{\CC_\infty}$, the image of $x$ under the natural inclusion $A_L\inj A_{\CC_\infty}\inj\Ocal_\Xcal(\Xcal)\inj\Ocal_{\Xcal,\xi}$ is a local parameter at $\xi$, which we again denote by $x$. Under the embedding
\[
    \Omega^1_{A/\FF_q}\otimes_A\Mcal_{\Xcal,\xi}\inj\CC_\infty(\!(x)\!)\,dx
\]
introduced in \S\ref{sec:special-function}, the element $dt\otimes1$ is sent to $dx$. Since $\rho$ is of dimension one, Theorem~\ref{thm:sf-residue}(i) implies that $g_{\pi_0}$ has at most a simple pole at $\xi$. Combining this with \eqref{eq:sf-residue}, we obtain the Laurent expansion
\begin{equation}\label{eq:sf-laurent}
    g_{\pi_0}=\frac{\pi_0}{x}+\sum_{i=0}^{\infty}c_ix^i,\qquad c_i\in\CC_\infty.
\end{equation}

We next construct a special function of $\rho^{\otimes n}$ from $h_{\lambda_0}$. Let
\[
    f_{h_{\lambda_0}}:(M_\rho)_{\TT_A}\longrightarrow\TT_A
\]
be the homomorphism corresponding to $h_{\lambda_0}$ under Theorem~\ref{thm:sf-motive}. Recall that $m=\kappa_\rho\in M_\rho$, so that
\[
    f_{h_{\lambda_0}}(m)=(1\otimes m)(h_{\lambda_0})=g_{\pi_0}.
\]
Taking the $n$-fold tensor product of $f_{h_{\lambda_0}}$, we obtain a $\TT_A$-linear homomorphism
\[
    f_{h_{\lambda_0}}^{\otimes n}:(M_\rho^{\otimes n})_{\TT_A}\longrightarrow\TT_A
\]
commuting with the $\tau$-actions, where we use the canonical identifications
\[
    (M_\rho^{\otimes n})_{\TT_A}\simeq(M_\rho)_{\TT_A}^{\otimes n},\qquad \TT_A^{\otimes n}\simeq\TT_A,
\]
with tensor products taken over $\TT_A$. By Theorem~\ref{thm:sf-motive}, there is a unique $h_{\lambda_0}^{\otimes n}\in\operatorname{sf}(\rho^{\otimes n})$ such that
\[
    f_{h_{\lambda_0}^{\otimes n}}=f_{h_{\lambda_0}}^{\otimes n}.
\]
By construction, we have
\begin{equation}\label{eq:sf-tensor-power}
    f_{h_{\lambda_0}^{\otimes n}}(m^{\otimes n})=g_{\pi_0}^n.
\end{equation}

Taking the residue of $dt\otimes h_{\lambda_0}^{\otimes n}$ at $\xi$, we obtain an element
\[
    \lambda_0^{\otimes n}:=\Res_\xi(dt\otimes h_{\lambda_0}^{\otimes n})\in\Lambda_{\rho^{\otimes n}}.
\]
With respect to the choice of coordinates $\kappa_n$ in Proposition~\ref{prop:tractable-jordan}, we write
\[
    [\lambda_0^{\otimes n}]_{\kappa_n}=(\lambda_{0,1}^{\otimes n},\ldots,\lambda_{0,n}^{\otimes n})^{\tr}.
\]
The following proposition expresses these coordinates in terms of the special function $g_{\pi_0}$.

\begin{prop}\label{prop:period-residue}
For every $1\leq j\leq n$, we have
\[
    \lambda_{0,j}^{\otimes n}=\Res_\xi(x^{j-1}g_{\pi_0}^n\,dt).
\]
In particular, $\lambda_{0,n}^{\otimes n}=\pi_0^n$.
\end{prop}

\begin{proof}
By Lemma~\ref{lem:residue-pairing}, Proposition~\ref{prop:tractable-jordan} and \eqref{eq:sf-tensor-power}, we obtain
\begin{align*}
    \lambda_{0,j}^{\otimes n}
    &=\omega_j(\lambda_0^{\otimes n})
    =\beta_{\rho^{\otimes n}}([x^{j-1}m^{\otimes n}])\left(\Res_\xi(dt\otimes h_{\lambda_0}^{\otimes n})\right)\\
    &=\Res_\xi(dt\,f_{h_{\lambda_0}^{\otimes n}}(x^{j-1}m^{\otimes n}))
    =\Res_\xi(x^{j-1}g_{\pi_0}^n\,dt),
\end{align*}
which proves the first assertion. Now, by \eqref{eq:sf-laurent}, we have
\[
    x^{n-1}g_{\pi_0}^n\in\frac{\pi_0^n}{x}+\CC_\infty[\![x]\!].
\]
Hence, we see that
\[
    \lambda_{0,n}^{\otimes n}=\Res_\xi(x^{n-1}g_{\pi_0}^n\,dt)=\pi_0^n,
\]
which completes the proof.
\end{proof}

We are now ready to prove the transcendence of the tractable coordinate of any period of $\rho^{\otimes n}$.

\begin{thm}\label{T:translastcoord}
Let $\lambda\in\Lambda_{\rho^{\otimes n}}$ be a nonzero period and write
\[
[\lambda]_{\kappa_n}=(\lambda_1,\ldots,\lambda_n)^{\tr}.
\]
Then there exists $c\in K^\times$ such that $\lambda_n=c\pi_0^n$. In particular, $\lambda_n$ is transcendental over $\ov K$.
\end{thm}

\begin{proof}
Since $\Lambda_{\rho^{\otimes n}}$ is a projective $A$-module of rank one and $\lambda_0^{\otimes n}\ne0$ by Proposition~\ref{prop:period-residue}, there exist nonzero elements $a,b\in A$ such that
\[
    \partial\rho_a^{\otimes n}(\lambda)=\partial\rho_b^{\otimes n}(\lambda_0^{\otimes n}).
\]
By Corollary~\ref{cor:tractable-line}, the linear form $\omega_n$ is tractable. Applying $\omega_n$ to both sides, we obtain
\[
    \ell(a)\lambda_n=\ell(b)\lambda_{0,n}^{\otimes n}.
\]
Thus, by Proposition~\ref{prop:period-residue}, we have
\[
    \lambda_n=\frac{\ell(b)}{\ell(a)}\pi_0^n.
\]
Since $\lambda_0$ is a nonzero period of $\rho$, its coordinate $\pi_0=[\lambda_0]_{\kappa_\rho}$ is transcendental over $\ov K$ by \cite[Thm.~5.1]{Yu86}. This proves the desired result.
\end{proof}

\subsection{Openness of the \texorpdfstring{$\pfk$}{p}-adic Galois image}\label{sec:galois-representation}
For every $n\geq 1$, recall that we regard $\rho^{\otimes n}$ as an Anderson $R$-module by restricting the $A$-action to $R$, and denote it by $\rho^{\otimes n}|_R$. Since $\rho^{\otimes n}$ is uniformizable and abelian, so is $\rho^{\otimes n}|_R$.

\begin{prop}[{cf. \cite[Lem.~7.3]{Gre19}}]\label{prop:tensor-power-rho-endomorphisms}
For every $n\geq1$, we have
\[
    \End_R(\rho^{\otimes n}|_R)=\End_A(\rho^{\otimes n})\simeq A.
\]
\end{prop}
\begin{proof}
Since $M_\rho^{\otimes n}$ is a projective $A_L$-module of rank one, every $A_L$-linear endomorphism of $M_\rho^{\otimes n}$ is given by multiplication by an element $b\in A_L$. Such an endomorphism commutes with the Frobenius action if and only if $\sigma(b)=b$. Since $A_L^\sigma=A$, the anti-equivalence in \S\ref{sec:effective-A-motive} yields
\[
    \End_A(\rho^{\otimes n})\simeq A.
\]
The first equality follows from Lemma~\ref{lem:restriction-of-scalars}.
\end{proof}

\begin{rem}
    In fact, since $\rho^{\otimes n}$ is an abelian Anderson $A$-module of rank one, by Remark~\ref{rmk:R-sumbodule-is-A-submodule}, $\rho^{\otimes n}|_R$ is a simple Anderson $R$-module. (cf. \cite[Lem.~ 7.2]{Gre19}).
\end{rem}

By Proposition~\ref{prop:tensor-power-rho-endomorphisms},
the $A$-action on $\rho^{\otimes n}|_R$ induces an action of
$F\otimes_R A=K$ on $\omega_B(M(\rho^{\otimes n}|_R))^\vee$.
Since $M_\rho^{\otimes n}$ is a projective $A_L$-module of
rank one, its restriction to $R_L$ has rank $[K:F]$.
It follows that $\omega_B(M(\rho^{\otimes n}|_R))^\vee$
is a one-dimensional $K$-vector space.
As explained in \S\ref{sec:motivic-galois-group}, the action
of the motivic Galois group commutes with the $K$-action.
Hence we obtain a closed immersion of algebraic groups over $F$
\begin{equation}\label{eq:motivic-centralizer}
    \Gamma_{M(\rho^{\otimes n}|_R)}
    \inj
    \underline{\Cent}_{\GL_F(\omega_B(M(\rho^{\otimes n}|_R))^\vee)}(K)
    \simeq\Res_{K/F}\GG_m,
\end{equation}
where the last isomorphism is induced by scalar multiplication.

Let $\pfk$ be a nonzero prime ideal of $R$.
By Lemma~\ref{lem. Tate module splits}, we have a natural
isomorphism
\[
    T_\pfk(\rho^{\otimes n}|_R)
    \simeq\prod_{\Qfk\mid\pfk}T_\Qfk(\rho^{\otimes n}).
\]
Since each $T_\Qfk(\rho^{\otimes n})$ is a free
$A_\Qfk$-module of rank one, $T_\pfk(\rho^{\otimes n}|_R)$
is a free module of rank one over
\[
    A\otimes_R R_\pfk\simeq\prod_{\Qfk\mid\pfk}A_\Qfk.
\]
Thus scalar multiplication induces isomorphisms
\[
    \Cent_{\Aut_{R_\pfk}(T_\pfk(\rho^{\otimes n}|_R))}(A)
    \simeq(A\otimes_R R_\pfk)^\times,\qquad    \Cent_{\GL_{F_\pfk}(V_\pfk(\rho^{\otimes n}|_R))}(K)
    \simeq(K\otimes_F F_\pfk)^\times.
\]
By the functoriality of \eqref{eq:dual-Betti-Tate},
the canonical isomorphism
\[
    V_\pfk(\rho^{\otimes n}|_R)
    \simeq F_\pfk\otimes_F\omega_B(M(\rho^{\otimes n}|_R))^\vee
\]
is $(K\otimes_F F_\pfk)$-linear.
Hence, taking $F_\pfk$-rational points in
\eqref{eq:motivic-centralizer} and applying
Proposition~\ref{prop:galois-image}, we obtain
\begin{equation}\label{eq:galois-image-centralizer}
    \im(\varrho_{\rho^{\otimes n}|_R,\pfk})
    \subset
    \Gamma_{M(\rho^{\otimes n}|_R)}(F_\pfk)
    \cap(A\otimes_R R_\pfk)^\times
\end{equation}
inside $(\Res_{K/F}\GG_m)(F_\pfk)=(K\otimes_F F_\pfk)^\times$.
In what follows, we regard $\varrho_{\rho^{\otimes n}|_R,\pfk}$
as a character with values in $(A\otimes_R R_\pfk)^\times$
via the above identification.

\begin{prop}\label{P:openimage}
For every $n\geq1$, the following hold.
\begin{enumerate}
    \item For every nonzero prime ideal $\pfk$ of $R$ and every $\gamma\in G_L$, we have
    \[
        \varrho_{\rho^{\otimes n}|_R,\pfk}(\gamma)
        =\varrho_{\rho|_R,\pfk}(\gamma)^n
    \]
    in $(A\otimes_R R_\pfk)^\times$.
    \item The closed immersion \eqref{eq:motivic-centralizer} is an isomorphism. In particular, we have
    \[
    \Gamma_{M(\rho^{\otimes n}|_R)}
    \simeq
    \underline{\Cent}_{\GL_F(\omega_B(M(\rho^{\otimes n}|_R))^\vee)}(K)
    \simeq\Res_{K/F}\GG_m
\]
over $F$ and, for every nonzero prime ideal $\pfk$ of $R$,
\[
    \left(\Gamma_{M(\rho^{\otimes n}|_R)}\right)_{F_\pfk}
    \simeq
    \underline{\Cent}_{\GL_{F_\pfk}(V_\pfk(\rho^{\otimes n}|_R))}(K)
    \simeq(\Res_{K/F}\GG_m)_{F_\pfk}
\]
over $F_\pfk$.
    \item For every nonzero prime ideal $\pfk$ of $R$, the image of $\varrho_{\rho^{\otimes n}|_R,\pfk}$ is open in $\Gamma_{M(\rho^{\otimes n}|_R)}(F_\pfk)$ if and only if $p\nmid n$.
\end{enumerate}
\end{prop}
\begin{proof}
Fix a nonzero prime ideal $\pfk$ of $R$.
First, by Lemma~\ref{lem. Tate module splits} and
Corollary~\ref{cor. Tate modules of tensor powers}, we have
isomorphisms of $(A\otimes_R R_\pfk)[G_L]$-modules
\[
    \begin{aligned}
        T_\pfk(\rho^{\otimes n}|_R)
        &\simeq \prod_{\Qfk\mid\pfk}T_\Qfk(\rho^{\otimes n})
        \simeq \prod_{\Qfk\mid\pfk}
            T_\Qfk(\rho)^{\otimes_{A_\Qfk}n}
        \simeq T_\pfk(\rho|_R)^{\otimes_{A\otimes_R R_\pfk}n}.
    \end{aligned}
\]
For every $\gamma\in G_L$, since $\gamma$ acts on
$T_\pfk(\rho|_R)$ by multiplication by
$\varrho_{\rho|_R,\pfk}(\gamma)$, its action on the $n$-th
tensor power is given by multiplication by
$\varrho_{\rho|_R,\pfk}(\gamma)^n$.
This proves (i).

Next, by Proposition~\ref{prop:tensor-power-rho-endomorphisms}
and the same argument over $\ov K$, the geometric endomorphism
ring of $\rho|_R$ is $A$, and all its
geometric endomorphisms are defined over $L$.
Hence, by \cite[Thm.~0.2]{PinkRutsche2009}, the image of
$\varrho_{\rho|_R,\pfk}$ is open in
\[
    \Cent_{\Aut_{R_\pfk}(T_\pfk(\rho|_R))}(A)
    \simeq (A\otimes_R R_\pfk)^\times.
\]
Since $(A\otimes_R R_\pfk)^\times$ is an open subgroup of
\[
    (K\otimes_F F_\pfk)^\times
    =(\Res_{K/F}\GG_m)(F_\pfk),
\]
the image of $\varrho_{\rho|_R,\pfk}$ is Zariski dense in
$(\Res_{K/F}\GG_m)_{F_\pfk}$. Since the $n$-th power map
\[
    [n]:(\Res_{K/F}\GG_m)_{F_\pfk}
    \longrightarrow(\Res_{K/F}\GG_m)_{F_\pfk}
\]
is dominant, it follows from (i) that the image of
$\varrho_{\rho^{\otimes n}|_R,\pfk}$ is also Zariski dense in
$(\Res_{K/F}\GG_m)_{F_\pfk}$.
Together with \eqref{eq:galois-image-centralizer}, this implies
that the closed immersion \eqref{eq:motivic-centralizer}
becomes an isomorphism after base change to $F_\pfk$,
and hence is an isomorphism over $F$ by faithful flatness.
Finally, the $K\otimes_F F_\pfk$-linearity of
\eqref{eq:dual-Betti-Tate} identifies the base change of
the centralizer in \eqref{eq:motivic-centralizer} with
\[
    \underline{\Cent}_{\GL_{F_\pfk}
    (V_\pfk(\rho^{\otimes n}|_R))}(K),
\]
which proves (ii).

To prove (iii), note that by (ii), we have
\[
    \Gamma_{M(\rho^{\otimes n}|_R)}(F_\pfk)
    \simeq (K\otimes_F F_\pfk)^\times
    \simeq \prod_{\Qfk\mid\pfk}K_\Qfk^\times.
\]
Moreover, by the proof of (ii), the image of
$\varrho_{\rho|_R,\pfk}$ is open in
\[
    (A\otimes_R R_\pfk)^\times
    \simeq \prod_{\Qfk\mid\pfk}A_\Qfk^\times.
\]
Suppose that $p\nmid n$. Since the $n$-th power map on
$(A\otimes_R R_\pfk)^\times$ is open, it follows from (i)
that the image of $\varrho_{\rho^{\otimes n}|_R,\pfk}$
is also open in $(A\otimes_R R_\pfk)^\times$, and hence
in $(K\otimes_F F_\pfk)^\times$.

Conversely, suppose that $p\mid n$. By (i), we have
\[
    \im(\varrho_{\rho^{\otimes n}|_R,\pfk})
    \subset \left((A\otimes_R R_\pfk)^\times\right)^p
    \simeq \prod_{\Qfk\mid\pfk}(A_\Qfk^\times)^p.
\]
For every $\Qfk\mid\pfk$, let $\pi_\Qfk$ be a uniformizer
of $A_\Qfk$. Since $b^p-1=(b-1)^p$ for every
$b\in A_\Qfk^\times$, we have
\[
    1+\pi_\Qfk^m\notin (A_\Qfk^\times)^p
    \qquad\text{whenever }p\nmid m.
\]
Thus $(A_\Qfk^\times)^p$ contains no neighborhood of $1$,
and consequently the image of
$\varrho_{\rho^{\otimes n}|_R,\pfk}$ is not open in
$(K\otimes_F F_\pfk)^\times$.
This proves (iii).
\end{proof}

\section{Periods and hyperderivative fields}\label{sec:period-hyper-fields}
\subsection{Algebraic independence of coordinates of periods}\label{sec:algebraic-independence}

Let $\rho$ be a Drinfeld $A$-module of rank one over $\ov K$. For every $n\geq1$, we define the \emph{period field} of $\rho^{\otimes n}$ by
\[
    \Pcal_n(\rho):=\ov K\left(\omega(\lambda)\mid\omega\in\Lie_{\rho^{\otimes n}}(\ov K)^\vee,\ \lambda\in\Lambda_{\rho^{\otimes n}}\right).
\]
Here, we recall that we view an element $\omega\in\Lie_{\rho^{\otimes n}}(\ov{K})^{\vee}$ as a $\CC_\infty$-linear form on $\Lie_{\rho^{\otimes n}}(\CC_\infty)$ by extension of scalars. Since $\Lambda_{\rho^{\otimes n}}$ is a projective $A$-module of rank one, any two nonzero periods differ by the action of an element of $K^\times$ induced by $\partial\rho^{\otimes n}$. Thus, for any choice of coordinates $\kappa:\rho^{\otimes n}\isoto\GG_a^n$ over $\ov K$ and any nonzero period $\lambda\in\Lambda_{\rho^{\otimes n}}$, writing $[\lambda]_\kappa=(\lambda_1,\ldots,\lambda_n)^{\tr}$, we have
\[
    \Pcal_n(\rho)=\ov K(\lambda_1,\ldots,\lambda_n).
\]

To prove the algebraic independence of  coordinates of periods of $\rho^{\otimes n}$, we recall the following result of Maurischat and Namoijam, stated in our notation.

\begin{thm}[{Maurischat--Namoijam, \cite[Thm.~5.8]{MN26}}]\label{thm:MN}
Let $(E,\phi)$ be a uniformizable abelian Anderson $R$-module of dimension $d$ defined over a finite extension $L$ of $F$, and let $\kappa:E\isoto\GG_a^d$ be a choice of coordinates over $L$ such that $[\partial\phi_t]_\kappa$ is in Jordan canonical form. Let $\Gamma_{M(E)}$ be the motivic Galois group of its associated effective $R$-motive. Suppose that there exists a nonzero prime ideal $\pfk$ of $R$ such that the image of the associated $\pfk$-adic Galois representation is open in $\Gamma_{M(E)}(F_\pfk)$. For any period $\lambda\in\Lambda_E$, if the tractable coordinates of $[\lambda]_\kappa$ are algebraically independent over $L$, then all entries of $[\lambda]_\kappa$ are algebraically independent over $L$.
\end{thm}

\begin{rem}
Although Theorem~\ref{thm:MN} is stated with respect to a choice of coordinates for which $[\partial\phi_t]_\kappa$ is in Jordan canonical form, it admits a coordinate-independent formulation in terms of tractable linear forms. Indeed, let $\omega_1,\ldots,\omega_s\in\Lie_E(L)^{\vee}$ be any $L$-basis of the space of tractable linear forms of $E$. Under the hypotheses of Theorem~\ref{thm:MN} on $E$ and its Galois representation, if $\omega_1(\lambda),\ldots,\omega_s(\lambda)$ are algebraically independent over $L$ for some period $\lambda\in\Lambda_E$, then $\eta_1(\lambda),\ldots,\eta_d(\lambda)$ are algebraically independent over $L$ for any $L$-basis $\eta_1,\ldots,\eta_d$ of $\Lie_E(L)^\vee$. 
\end{rem}

Since $A$ is finitely generated over $\FF_q$, there exists a finite extension $L$ of $K$ in $\ov K$ over which $\rho$ admits a model over $L$. Moreover, since the formation of tensor powers is compatible with the base change, each $\rho^{\otimes n}$ also admits a model over $L$. In what follows, we use the same notation $\rho$ and $\rho^{\otimes n}$ for these models over $L$ and their base changes to $\ov K$. Under this identification, their exponential maps, period lattices and special functions remain unchanged.
We thus retain the notation of \S\ref{sec:tractable-coordinate} and \S\ref{sec:transcendence}. In particular, for every $n\geq1$, we let $\kappa_n:\rho^{\otimes n}\isoto\GG_a^n$ be the choice of coordinates over $L$ constructed in Proposition~\ref{prop:tractable-jordan}. 

We are now ready to prove our next result.

\begin{thm}\label{thm:main-restated}
Let $\rho$ be a Drinfeld $A$-module of rank one over $\ov K$, and let $n$ be a positive integer with $p\nmid n$. For any choice of coordinates $\kappa:\rho^{\otimes n}\isoto\GG_a^n$ over $\ov K$ and any nonzero period $\lambda\in\Lambda_{\rho^{\otimes n}}$, the entries of $[\lambda]_\kappa$ are algebraically independent over $\ov K$. In particular, we have
\[
    \trdeg_{\ov K}\Pcal_n(\rho)=n.
\]
\end{thm}
\begin{proof}As explained above, we may work with a model of $\rho$ over a finite extension $L$ of $K$. By Proposition~\ref{prop:tractable-jordan} and Corollary~\ref{cor:tractable-line}, we know that there exists a choice of coordinates $\kappa_n:\rho^{\otimes n}\to\mathbb{G}_a^n$ over $L$ so that $[\partial\rho_t^{\otimes n}]_{\kappa_n}$ is in Jordan canonical form and the last coordinate is the unique tractable coordinate. On the other hand, by Proposition~\ref{P:openimage}(iii), we see that for any nonzero prime ideal $\pfk$ of $R$, the image of the associated $\pfk$-adic Galois representation is open in $\Gamma_{M(\rho^{\otimes n}|_R)}(F_\pfk)$. Combining Theorem~\ref{T:translastcoord} and Theorem~\ref{thm:MN}, we conclude that the entries of $[\lambda]_{\kappa_n}$ are algebraically independent over $L$, and hence over $\ov K$. Since the change of coordinates from $[\lambda]_{\kappa_n}$ to $[\lambda]_\kappa$ is given by an invertible matrix over $\ov K$, the assertion follows.
\end{proof}

Combining Theorem~\ref{thm:main-restated} with the residue formula in Proposition~\ref{prop:period-residue}, we can also describe the period field $\Pcal_n(\rho)$ when $p$ divides $n$.  \begin{cor}\label{cor:main-cor}
Let $\rho$ be a Drinfeld $A$-module of rank one over $\ov K$, and write $n=p^s n_0$ with $s\geq0$ and $p\nmid n_0$. Then we have
\[
    \Pcal_n(\rho)=\Pcal_{n_0}(\rho)^{p^s}.
\]
In particular, we have 
\[\trdeg_{\ov K}\Pcal_n(\rho)=n_0.\]
Moreover, for the choice of coordinates $\kappa_n$ and any nonzero period $\lambda\in\Lambda_{\rho^{\otimes n}}$, the entries of $[\lambda]_{\kappa_n}$ indexed by $p^s,2p^s,\ldots,n_0p^s=n$ are algebraically independent over $\ov K$ and generate $\Pcal_n(\rho)$. For $\lambda_0^{\otimes n}$ as in Proposition~\ref{prop:period-residue}, all the other entries vanish.
\end{cor}
\begin{proof}
 By Proposition~\ref{prop:period-residue}, the entry $\lambda_{0,j}^{\otimes n}$ is precisely the coefficient of $x^{-j}$ in the Laurent expansion of $g_{\pi_0}^n$ at $\xi$. Since $g_{\pi_0}^n=(g_{\pi_0}^{n_0})^{p^s}$, we have
\[
    \lambda_{0,j}^{\otimes n}
    =
    \begin{cases}
        (\lambda_{0,j/p^s}^{\otimes n_0})^{p^s}, & p^s\mid j,\\
        0, & p^s\nmid j
    \end{cases}
\]
as desired.  Note that, since $\ov K$ is perfect, we obtain
\[
    \Pcal_n(\rho)
    =\ov K(\lambda_{0,1}^{\otimes n},\ldots,\lambda_{0,n}^{\otimes n})
    =\Pcal_{n_0}(\rho)^{p^s}.
\]
Since $p\nmid n_0$, Theorem~\ref{thm:main-restated} implies that the entries of $[\lambda_0^{\otimes n}]_{\kappa_n}$ indexed by $p^s,2p^s,\ldots,n_0p^s=n$ are algebraically independent over $\ov K$. In particular, we have $\trdeg_{\ov K}\Pcal_n(\rho)=n_0$.

Now let $\lambda\in\Lambda_{\rho^{\otimes n}}$ be any nonzero period and write $[\lambda]_{\kappa_n}=(\lambda_1,\ldots,\lambda_n)^{\tr}$. Since $\Lambda_{\rho^{\otimes n}}$ is a projective $A$-module of rank one, there exist nonzero elements $a,b\in A$ such that
\[
    \partial\rho_a^{\otimes n}(\lambda)
    =\partial\rho_b^{\otimes n}(\lambda_0^{\otimes n}).
\]
By Proposition~\ref{prop:tractable-jordan}, the matrices representing $\partial\rho_a^{\otimes n}$ and $\partial\rho_b^{\otimes n}$ commute with $J_n(0)$ and hence are invertible upper triangular matrices over $\ov K$. Consequently, there exists an invertible upper triangular matrix $B\in\GL_n(\ov K)$ such that
\[
    [\lambda]_{\kappa_n}=B[\lambda_0^{\otimes n}]_{\kappa_n}.
\]
Since $\lambda_{0,j}^{\otimes n}=0$ whenever $p^s\nmid j$, we obtain
\[
    \begin{pmatrix}
        \lambda_{p^s}\\
        \lambda_{2p^s}\\
        \vdots\\
        \lambda_n
    \end{pmatrix}
    =
    B'
    \begin{pmatrix}
        \lambda_{0,p^s}^{\otimes n}\\
        \lambda_{0,2p^s}^{\otimes n}\\
        \vdots\\
        \lambda_{0,n}^{\otimes n}
    \end{pmatrix},
\]
where $B'$ is the invertible upper triangular submatrix of $B$ obtained by retaining the rows and columns indexed by $p^s,2p^s,\ldots,n$. This proves the remaining assertion.
\end{proof}

\begin{rem}\label{rem:pnmid n iff open image iff alg indep}
Combining Proposition~\ref{P:openimage}(iii) with Theorem~\ref{thm:main-restated} and Corollary~\ref{cor:main-cor}, we see that the following conditions are equivalent for every $n\geq1$:
\begin{enumerate}
    \item $p\nmid n$.
    \item $\trdeg_{\ov K}\Pcal_n(\rho)=n$.
    \item For some (equivalently, every) nonzero prime ideal $\pfk$ of $R$, the image of $\varrho_{\rho^{\otimes n}|_R,\pfk}$ is open in $\Gamma_{M(\rho^{\otimes n}|_R)}(F_\pfk)$.
\end{enumerate}
In particular, for tensor powers of Drinfeld $A$-modules of rank one, the openness hypothesis in Theorem~\ref{thm:MN} is also necessary for the algebraic independence of all coordinates of a nonzero period.
\end{rem}

\subsection{Hyperderivative fields}\label{sec:hyperderivatives}

As an application of Theorem~\ref{thm:main-restated} and Corollary~\ref{cor:main-cor}, we establish the algebraic independence of the values of hyperderivatives of special functions associated with Drinfeld $A$-modules of rank one. We keep the notation of the preceding subsections. For our computations in this subsection, we use the local parameter $x=t\otimes1-1\otimes\theta$ and the special function $g_{\pi_0}$ fixed in \S\ref{sec:transcendence}. The independence of the hyperderivative fields from these choices will be established in Proposition~\ref{prop:hyperderivative-invariance}.

For every $i\geq0$, we define the $i$-th hyperderivative with respect to $x$ to be the $\CC_\infty$-linear map
\[
    \partial_x^{(i)}:\Frac(\widehat{\Ocal}_{\Xcal,\xi})\longrightarrow\Frac(\widehat{\Ocal}_{\Xcal,\xi})
\]
given, under the identification $\Frac(\widehat{\Ocal}_{\Xcal,\xi})\simeq\CC_\infty(\!(x)\!)$, by
\[
    \partial_x^{(i)}\left(\sum_{j=-N}^{\infty}a_jx^j\right)
    =\sum_{j=-N}^{\infty}\binom{j}{i}a_jx^{j-i},
\]
where the binomial coefficients are taken modulo $p$. Since taking hyperderivatives preserves the convergence of Laurent series in a punctured neighborhood of $\xi$, the map $\partial_x^{(i)}$ preserves both $\Mcal_{\Xcal,\xi}$ and $\Ocal_{\Xcal,\xi}$.

For any $f\in\widehat{\Ocal}_{\Xcal,\xi}$, we write $f(\xi)$ for its image under the natural extension of the evaluation map, as in the following commutative diagram
\[
    \begin{tikzcd}
        \Ocal_{\Xcal,\xi} \arrow[r,hook] \arrow[d,"\bmod\,\mfk_{\Xcal,\xi}"]
        & \widehat{\Ocal}_{\Xcal,\xi} \arrow[r,"\sim"] \arrow[d,"\bmod\,\mfk_{\Xcal,\xi}\widehat{\Ocal}_{\Xcal,\xi}"]
        & \CC_\infty[\![x]\!] \arrow[d,"x\mapsto0"]\\
        \CC_\infty \arrow[r,equal]
        & \CC_\infty \arrow[r,equal]
        & \CC_\infty.
    \end{tikzcd}
\]

By \eqref{eq:sf-laurent}, the function
\[
    G_{\pi_0}:=xg_{\pi_0}\in\Ocal_{\Xcal,\xi} 
\]
is regular at $\xi$. For every $i\geq0$, we put
\[
    \alpha_i:=\partial_x^{(i)}G_{\pi_0}(\xi).
\]
In particular, we have $\alpha_0=\pi_0$ and $\alpha_i=c_{i-1}$ for every $i\geq1$. For every $N\geq0$, we define the \emph{$N$-th hyperderivative field} of $\rho$ by
\[
    \Hcal_N(\rho):=\ov K(\alpha_0,\ldots,\alpha_N).
\]
Although the values $\alpha_i$ depend on the choices made in their construction, we first show that the fields $\Hcal_N(\rho)$ are independent of these choices.

\begin{prop}\label{prop:hyperderivative-invariance}
Let $\kappa:\rho\isoto\GG_a$ be any choice of coordinate over $\ov K$, let $h\in\operatorname{sf}(\rho)$ be any nonzero special function, and let $y$ be any local parameter of $(A_{\ov K})_{J_{\ov K}}$. Put $g:=[h]_\kappa$. Then, for every $N\geq0$, we have
\[
    \Hcal_N(\rho)=\ov K\left(\partial_y^{(i)}(yg)(\xi)\mid0\leq i\leq N\right).
\]
In particular, the field $\Hcal_N(\rho)$ depends only on $\rho$ and $N$.
\end{prop}
\begin{proof}
Recall that the natural inclusion $A_{\ov K}\inj\Ocal_\Xcal(\Xcal)\inj\Ocal_{\Xcal,\xi}$ sends $x$ to a local parameter at $\xi$, which we again denote by $x$. Passing to the local ring at $J_{\ov K}$ and then to completions, we obtain the commutative diagram
\[
    \begin{tikzcd}
        (A_{\ov K})_{J_{\ov K}}
        \arrow[r,hook]
        \arrow[d,hook]
        & \Ocal_{\Xcal,\xi}
        \arrow[d,hook]\\
        \widehat{(A_{\ov K})_{J_{\ov K}}}
        \arrow[r,hook]
        \arrow[d,"\sim"]
        & \widehat{\Ocal}_{\Xcal,\xi}
        \arrow[d,"\sim"]\\
        \ov K[\![x]\!]
        \arrow[r,hook]
        & \CC_\infty[\![x]\!].
    \end{tikzcd}
\]
Since $y/x$ is a unit in $(A_{\ov K})_{J_{\ov K}}$, its image is a unit in $\Ocal_{\Xcal,\xi}$. Hence $y$ is also a local parameter at $\xi$. Via the above diagram, we identify
\[
    \ov K[\![x]\!]=\ov K[\![y]\!]
    \subset\widehat{\Ocal}_{\Xcal,\xi}.
\]

Since $\kappa\circ\kappa_\rho^{-1}$ is an automorphism of $\GG_a$ over $\ov K$, there exists $c\in\ov K^\times$ such that $\kappa=c\kappa_\rho$. Moreover, since $\operatorname{sf}(\rho)$ is a projective $A$-module of rank one, there exist nonzero elements $a,b\in A$ such that $ah=bh_{\lambda_0}$. It follows that
\[
    g=c\frac{b}{a}g_{\pi_0}.
\]
Now, put
\[
    u:=c\frac{b}{a}\frac{y}{x}\in((A_{\ov K})_{J_{\ov K}})^\times.
\]
Then we obtain
\[
    yg=uG_{\pi_0}.
\]
For every $i\geq0$, put
\[
    \beta_i:=\partial_y^{(i)}(yg)(\xi).
\]
Then, in $\widehat{\Ocal}_{\Xcal,\xi}$, we have
\[
    \sum_{i=0}^{\infty}\beta_iy^i
    =u\sum_{i=0}^{\infty}\alpha_ix^i.
\]
Since $u\in\ov K[\![y]\!]^\times$ and $x\in y\ov K[\![y]\!]^\times$, comparing the coefficients of $y^i$ gives
\[
    \beta_i\in\ov K(\alpha_0,\ldots,\alpha_i)
\]
for every $i\geq0$. Conversely, since $u^{-1}\in\ov K[\![x]\!]^\times$ and $y\in x\ov K[\![x]\!]^\times$, comparing the coefficients of $x^i$ after multiplying both sides by $u^{-1}$ gives
\[
    \alpha_i\in\ov K(\beta_0,\ldots,\beta_i).
\]
Consequently, for every $N\geq0$, we have
\[
    \Hcal_N(\rho)
    =\ov K(\alpha_0,\ldots,\alpha_N)
    =\ov K(\beta_0,\ldots,\beta_N),
\]
as desired.
\end{proof}

We next relate the values of hyperderivatives to the period coordinates of $\rho^{\otimes n}$. By Proposition~\ref{prop:period-residue}, we have
\begin{equation}\label{eq:period-hyperderivatives}
    \lambda_{0,j}^{\otimes n}
    =\Res_\xi(x^{j-n-1}G_{\pi_0}^n\,dt)
    =\partial_x^{(n-j)}(G_{\pi_0}^n)(\xi)
\end{equation}
for every $n\geq1$ and $1\leq j\leq n$. Combining \eqref{eq:period-hyperderivatives} with Theorem~\ref{thm:main-restated}, we obtain the following result.

\begin{thm}\label{thm:hyperderivative-independence}
The family $(\alpha_i)_{i\geq0}$ is algebraically independent over $\ov K$. In particular, for every $N\geq0$, we have
\[
    \trdeg_{\ov K}\Hcal_N(\rho)=N+1.
\]
Moreover, for every positive integer $n=p^sn_0$ with $p\nmid n_0$, we have
\[
    \Pcal_n(\rho)=\ov K\left(\alpha_0^n,\left(\frac{\alpha_1}{\alpha_0}\right)^{p^s},\ldots,\left(\frac{\alpha_{n_0-1}}{\alpha_0}\right)^{p^s}\right).
\]
The same assertions hold with $\alpha_i$ replaced by $\beta_i:=\partial_y^{(i)}(yg)(\xi)$ for any choice of $g$ and $y$ as in Proposition~\ref{prop:hyperderivative-invariance}.
\end{thm}
\begin{proof}
We first consider the case where $p\nmid n$. By \eqref{eq:period-hyperderivatives} and the Leibniz rule for hyperderivatives, we have
\[
    \lambda_{0,n-i}^{\otimes n}
    =\sum_{\substack{i_1+\cdots+i_n=i\\i_1,\ldots,i_n\geq0}}
    \alpha_{i_1}\cdots\alpha_{i_n}
\]
for every $0\leq i\leq n-1$. Since $\Pcal_n(\rho)\subset\Hcal_{n-1}(\rho)$ by the above formula and $\Hcal_{n-1}(\rho)$ is generated over $\ov K$ by $n$ elements, it follows from Theorem~\ref{thm:main-restated} that
\[
    \trdeg_{\ov K}\Hcal_{n-1}(\rho)
    =\trdeg_{\ov K}\Pcal_n(\rho)=n.
\]
By choosing $n$ sufficiently large with $p\nmid n$, we conclude that the family $(\alpha_i)_{i\geq0}$ is algebraically independent over $\ov K$.

We next determine the period field $\Pcal_n(\rho)$, still assuming that $p\nmid n$. By the above formula, we have $\lambda_{0,n}^{\otimes n}=\alpha_0^n$, and for every $1\leq i\leq n-1$, we have
\[
    \frac{\lambda_{0,n-i}^{\otimes n}}{\alpha_0^n}
    =n\frac{\alpha_i}{\alpha_0}
    +P_i\left(\frac{\alpha_1}{\alpha_0},\ldots,\frac{\alpha_{i-1}}{\alpha_0}\right)
\]
for some polynomial $P_i\in\FF_p[T_1,\ldots,T_{i-1}]$. Since $p\nmid n$, it follows by induction on $i$ that
\begin{equation}\label{eq:period-field-hyperderivatives}
    \Pcal_n(\rho)
    =\ov K\left(\alpha_0^n,\frac{\alpha_1}{\alpha_0},\ldots,\frac{\alpha_{n-1}}{\alpha_0}\right),\qquad\Hcal_{n-1}(\rho)=\Pcal_n(\rho)(\alpha_0).
\end{equation}

Now write $n=p^sn_0$ with $p\nmid n_0$. Since $\Pcal_n(\rho)=\Pcal_{n_0}(\rho)^{p^s}$ by Corollary~\ref{cor:main-cor} and \eqref{eq:period-field-hyperderivatives}, we obtain 
\[
    \Pcal_n(\rho)=\ov K\left(\alpha_0^n,\left(\frac{\alpha_1}{\alpha_0}\right)^{p^s},\ldots,\left(\frac{\alpha_{n_0-1}}{\alpha_0}\right)^{p^s}\right).
\]
By Proposition~\ref{prop:hyperderivative-invariance}, we have $\ov K(\beta_0,\ldots,\beta_N)=\Hcal_N(\rho)$ for every $N\geq0$. Hence the family $(\beta_i)_{i\geq0}$ is also algebraically independent over $\ov K$. Finally, keeping the notation from the proof of Proposition~\ref{prop:hyperderivative-invariance}, we recall that
\[
    \sum_{i=0}^{\infty}\beta_iy^i
    =u\sum_{i=0}^{\infty}\alpha_ix^i.
\]
Comparing the constant terms, we obtain $\beta_0=u(\xi)\alpha_0$. Hence we have
\[
    \sum_{i=0}^{\infty}\frac{\beta_i}{\beta_0}y^i
    =\frac{u}{u(\xi)}\sum_{i=0}^{\infty}\frac{\alpha_i}{\alpha_0}x^i.
\]
By comparing coefficients as in the proof of Proposition~\ref{prop:hyperderivative-invariance}, we obtain
\[
    \ov K\left(\frac{\beta_1}{\beta_0},\ldots,\frac{\beta_N}{\beta_0}\right)
    =
    \ov K\left(\frac{\alpha_1}{\alpha_0},\ldots,\frac{\alpha_N}{\alpha_0}\right)
\]
for every $N\geq0$. Since $\ov K$ is perfect and $\beta_0^n=u(\xi)^n\alpha_0^n$ with $u(\xi)\in\ov K^\times$, it follows that
\[
    \Pcal_n(\rho)=\ov K\left(\beta_0^n,\left(\frac{\beta_1}{\beta_0}\right)^{p^s},\ldots,\left(\frac{\beta_{n_0-1}}{\beta_0}\right)^{p^s}\right).
\]
\end{proof}

\begin{rem}\label{rem:hyperderivative-extension}
In the notation of Theorem~\ref{thm:hyperderivative-independence}, we have
\[
    [\Hcal_{n_0-1}(\rho):\Pcal_n(\rho)]=n_0p^{sn_0}.
\]
Indeed, by the algebraic independence of $\alpha_0,\ldots,\alpha_{n_0-1}$ and the description of $\Pcal_n(\rho)$ in Theorem~\ref{thm:hyperderivative-independence}, one checks that
\[
    [\Hcal_{n_0-1}(\rho):\Pcal_{n_0}(\rho)]=n_0
    \qquad\text{and}\qquad
    [\Pcal_{n_0}(\rho):\Pcal_n(\rho)]=p^{sn_0}.
\]
Moreover, if $p\nmid n$, then $\Hcal_{n-1}(\rho)=\Pcal_n(\rho)(\alpha_0)$ is the splitting field of the separable polynomial $X^n-\alpha_0^n$ over $\Pcal_n(\rho)$. Since $\ov K$ contains all $n$-th roots of unity, the extension $\Hcal_{n-1}(\rho)/\Pcal_n(\rho)$ is cyclic Galois of degree $n$.
\end{rem}

\begin{cor}\label{cor:hyper}
The family $(\partial_x^{(i)}g_{\pi_0})_{i\geq0}$ is algebraically independent over $\ov K(\!(x)\!)$, and hence over $\Frac(A_{\ov K})$. The same assertion holds with $g_{\pi_0}$ and $x$ replaced by $g$ and $y$, respectively, for any choice of $g$ and $y$ as in Proposition~\ref{prop:hyperderivative-invariance}.
\end{cor}
\begin{proof}
We first show that the family $(\partial_x^{(i)}G_{\pi_0})_{i\geq0}$ is algebraically independent over $\ov K(\!(x)\!)$. Suppose, to the contrary, that there exist $N\geq0$ and a nonzero polynomial $P\in\ov K(\!(x)\!)[X_0,\ldots,X_N]$ such that
\[
    P(G_{\pi_0},\partial_x^{(1)}G_{\pi_0},\ldots,\partial_x^{(N)}G_{\pi_0})=0.
\]
Multiplying $P$ by a suitable power of $x$, we may assume that $P\in\ov K[\![x]\!][X_0,\ldots,X_N]$ and that its reduction $\overline{P}$ modulo $x$ is nonzero. Since $\partial_x^{(i)}G_{\pi_0}\in\CC_\infty[\![x]\!]$ and $\partial_x^{(i)}G_{\pi_0}(\xi)=\alpha_i$ for every $i\geq0$, reducing the above relation modulo $x$ yields
\[
    \overline{P}(\alpha_0,\ldots,\alpha_N)=0.
\]
However, by Theorem~\ref{thm:hyperderivative-independence}, $\overline{P}$ must be identically zero. Therefore, it is a contradiction to our assumption on $\overline{P}$, finishing the proof of the first assertion.

We now prove the second assertion. Since $G_{\pi_0}=xg_{\pi_0}$, the Leibniz rule for hyperderivatives gives
\[
    \partial_x^{(i)}G_{\pi_0}
    =x\partial_x^{(i)}g_{\pi_0}+\partial_x^{(i-1)}g_{\pi_0}
\]
for every $i\geq1$. It follows that, for every $N\geq0$, we have
\begin{align*}
    \ov K(\!(x)\!)(G_{\pi_0},\partial_x^{(1)}G_{\pi_0},\ldots,\partial_x^{(N)}G_{\pi_0})
    =\ov K(\!(x)\!)(g_{\pi_0},\partial_x^{(1)}g_{\pi_0},\ldots,\partial_x^{(N)}g_{\pi_0}).
\end{align*}
Hence the family $(\partial_x^{(i)}g_{\pi_0})_{i\geq0}$ is algebraically independent over $\ov K(\!(x)\!)$. For any choice of $g$ and $y$ as in Proposition~\ref{prop:hyperderivative-invariance}, Theorem~\ref{thm:hyperderivative-independence} implies that the values $(\partial_y^{(i)}(yg)(\xi))_{i\geq0}$ are algebraically independent over $\ov K$. Hence the same argument applies to $g$ and $y$.
\end{proof}

\begin{rem}When $A=\mathbb{F}_q[t]$ and $\rho$ is the Carlitz module, Corollary \ref{cor:hyper} recovers the hypertranscendence of the Anderson--Thakur function over $\ov K(t)$ established by Maurischat in \cite[Thm.~7.2]{Mau18}.
\end{rem}

\subsection{Explicit coordinates and formulas for periods}\label{sec:explicit-formulas}

We conclude this paper by making explicit the choice of coordinates in Proposition~\ref{prop:tractable-jordan}, the associated $A$-action, and the period formulas obtained in the preceding subsections.

Let $\ww{b}:=(b_1,\ldots,b_n)$ be an $L\{\tau\}$-basis of $M_\rho^{\otimes n}$. Under the identification $\rho^{\otimes n}\simeq E_{M_\rho^{\otimes n}}$ in \S\ref{sec:effective-A-motive}, this basis induces a choice of coordinates $\kappa_{\ww{b}}:\rho^{\otimes n}\isoto\GG_a^n$ given on points by
\[
    f\longmapsto(f(b_1),\ldots,f(b_n))^{\tr}.
\]
Recall that $m=\kappa_\rho\in M_\rho$ and that $m^{\otimes n}$ is a basis of $(M_\rho^{\otimes n})_{J_L}$ over $(A_L)_{J_L}$. We consider the two $L$-bases
\[
    [b_1],\ldots,[b_n]
    \qquad\text{and}\qquad
    [m^{\otimes n}],[xm^{\otimes n}],\ldots,[x^{n-1}m^{\otimes n}]
\]
of $\coker(\tau_{M_\rho}^{\otimes n})$, where the former is induced by the $L\{\tau\}$-basis $\ww{b}$ of $M_\rho^{\otimes n}$ and the latter by the local parameter $x$ and the basis $m^{\otimes n}$ of $(M_\rho^{\otimes n})_{J_L}$ as in Lemma~\ref{lem:tractable-local}. Let $B=(B_{ij})\in\GL_n(L)$ be the change-of-basis matrix given by
\[
    \begin{pmatrix}
        [b_1]\\
        \vdots\\
        [b_n]
    \end{pmatrix}
    =
    B
    \begin{pmatrix}
        [m^{\otimes n}]\\
        [xm^{\otimes n}]\\
        \vdots\\
        [x^{n-1}m^{\otimes n}]
    \end{pmatrix}.
\]
To describe the entries of $B$ explicitly, we write $b_i'$ for the unique element of $(A_L)_{J_L}$ satisfying
\[
    b_i=b_i'\cdot m^{\otimes n}
\]
in $(M_\rho^{\otimes n})_{J_L}$. Via the natural inclusions $(A_L)_{J_L}\inj\Ocal_{\Xcal,\xi}\inj\widehat{\Ocal}_{\Xcal,\xi}$,
we may regard $b_i'$ as an element of $\widehat{\Ocal}_{\Xcal,\xi}$. By the definition of $B$ and the identification in Lemma~\ref{lem:tractable-local}, we have
\begin{equation}\label{eq:coordinate-change}
    b_i'
    \equiv\sum_{j=1}^n(1\otimes B_{ij})x^{j-1}
    \pmod{x^n(A_L)_{J_L}}.
\end{equation}
Taking the $(j-1)$-st hyperderivative of both sides and evaluating at $\xi$, we obtain
\[
    B_{ij}=\partial_x^{(j-1)}b_i'(\xi)
\]
for every $1\leq i,j\leq n$. Applying $\beta_{\rho^{\otimes n}}$ entrywise to \eqref{eq:coordinate-change}, we obtain
\[
    \begin{pmatrix}
        d(\kappa_{\ww{b}})_1\\
        \vdots\\
        d(\kappa_{\ww{b}})_n
    \end{pmatrix}
    =
    B
    \begin{pmatrix}
        \omega_1\\
        \vdots\\
        \omega_n
    \end{pmatrix}.
\]
Consequently, we may take $\kappa_n:=B^{-1}\circ\kappa_{\ww{b}}$ in Proposition~\ref{prop:tractable-jordan}. Now, note that since $\ww{b}$ is an $L\{\tau\}$-basis of $M_\rho^{\otimes n}$, for every $a\in A$, there exist unique matrices $C_k(a)\in\Mat_n(L)$ for $k\geq0$, all but finitely many of which are zero, such that
\[
    (a\otimes1)
    \begin{pmatrix}
        b_1\\
        \vdots\\
        b_n
    \end{pmatrix}
    =
    \sum_{k\geq0}C_k(a)\tau^k
    \begin{pmatrix}
        b_1\\
        \vdots\\
        b_n
    \end{pmatrix}.
\]
Since $\kappa_n=B^{-1}\circ\kappa_{\ww{b}}$, we obtain
\begin{equation}\label{eq:explicit-A-action}
    [\rho_a^{\otimes n}]_{\kappa_n}
    =B^{-1}[\rho_a^{\otimes n}]_{\kappa_{\ww{b}}}B
    =\sum_{k\geq0}B^{-1}C_k(a)B^{(k)}\tau^k.
\end{equation}

The constant coefficient of \eqref{eq:explicit-A-action} admits a description independent of the choice of the basis $b_1,\ldots,b_n$.

\begin{prop}\label{prop:explicit-tangent-action}
For every $a\in A$, we have
\begin{equation}\label{eq:explicit-tangent-action}
    [\partial\rho_a^{\otimes n}]_{\kappa_n}=\sum_{i=0}^{n-1}\partial_x^{(i)}(a\otimes1)(\xi)J_n(0)^i.
\end{equation}
In particular, the diagonal entries of this matrix are all equal to $(a\otimes1)(\xi)=\ell(a)$.
\end{prop}
\begin{proof}
By \eqref{eq:local-x-algebra} and the definition of the hyperderivatives, we have
\[
    a\otimes1\equiv\sum_{i=0}^{n-1}\left(1\otimes\partial_x^{(i)}(a\otimes1)(\xi)\right)x^i\pmod{J_L^n}.
\]
By Lemma~\ref{lem:tractable-local}, the ideal $J_L^n$ annihilates $\coker(\tau_{M_\rho}^{\otimes n})$ and hence $\Lie_{\rho^{\otimes n}}(L)^\vee$ under \eqref{eq:cotangent}. It therefore also annihilates $\Lie_{\rho^{\otimes n}}(L)$. Since the action of $x$ on $\Lie_{\rho^{\otimes n}}(L)$ is represented by $J_n(0)$ in the coordinates $\kappa_n$, the desired formula follows.
\end{proof}

Equivalently, the matrix in \eqref{eq:explicit-tangent-action} is the upper triangular matrix
\[
    \begin{pmatrix}
        \ell(a)&\partial_x^{(1)}(a\otimes1)(\xi)&\cdots&\partial_x^{(n-1)}(a\otimes1)(\xi)\\
        &\ell(a)&\ddots&\vdots\\
        &&\ddots&\partial_x^{(1)}(a\otimes1)(\xi)\\
        &&&\ell(a)
    \end{pmatrix}.
\]
Since $x=t\otimes1-1\otimes\theta$, we recover Proposition~\ref{prop:tractable-jordan} upon taking $a=t$.

We then illustrate the idea explicitly in the case of elliptic curves.
\begin{ex}\label{ex:elliptic-coordinates}
Suppose that $X$ is an elliptic curve over $\FF_q$ given by a Weierstrass equation
\[
    y^2+a_1ty+a_3y=t^3+a_2t^2+a_4t+a_6
\]
with $\infty$ being the point at infinity. Let $\rho$ be the sign-normalized Drinfeld $A$-module considered in \cite{Gre22}, and suppose that $L$ contains its field of definition. We put $X_L:=X\times_{\FF_q}\Spec L$ and $U:=\Spec A_L$.
Following the construction of \cite[\S3]{Gre22}, let $f$ be the shtuka function associated with $\rho$ and let $V$ be the corresponding point of $X_L$ satisfying
\[
    \operatorname{div}(f)=(V^{(1)})-(V)+(\xi)-(\infty).
\]
The effective $A$-motive $M_\rho$ admits the geometric realization
\[
    M_\rho\simeq\Gamma(U,\Ocal_{X_L}(V)),
\]
where the $\tau$-action on the right-hand side is given by $g\mapsto fg^{(1)}$. Taking $\kappa_\rho$ to be the coordinate used in \cite{Gre22}, the element $m=\kappa_\rho$ corresponds to the constant function $1$ under this identification. Moreover, by \cite[Prop.~3.1 and Rem.~3.2]{Gre22}, we have
\[
    M_\rho^{\otimes n}\simeq\Gamma(U,\Ocal_{X_L}(nV)),
\]
where the $\tau$-action is given by $g\mapsto f^ng^{(1)}$ and $m^{\otimes n}$ corresponds to the constant function $1$.

For $n\geq2$, let $\ww{g}:=(g_1,\ldots,g_n)$ be the $L\{\tau\}$-basis of $M_\rho^{\otimes n}$ constructed by Green in \cite[\S3 and Proposition~3.3]{Gre22} using the shtuka data associated with $\rho$. Since $m^{\otimes n}$ corresponds to the constant function $1$, the matrix $B$ from the preceding construction is given by
\[
    B=
    \begin{pmatrix}
        g_1(\xi)&\partial_x^{(1)}g_1(\xi)&\cdots&\partial_x^{(n-1)}g_1(\xi)\\
        g_2(\xi)&\partial_x^{(1)}g_2(\xi)&\cdots&\partial_x^{(n-1)}g_2(\xi)\\
        \vdots&\vdots&&\vdots\\
        g_n(\xi)&\partial_x^{(1)}g_n(\xi)&\cdots&\partial_x^{(n-1)}g_n(\xi)
    \end{pmatrix}.
\]
Furthermore, by the definition of $g_i$ in \cite[(19)]{Gre22}, we have $\ord_\xi(g_i)\geq i-1$ for every $1\leq i\leq n$. Consequently, $B$ is an invertible upper triangular matrix, and we may take
\[
    \kappa_n=B^{-1}\circ\kappa_{\ww{g}}.
\]

To illustrate the above construction, we consider the elliptic curve
\[
    X:y^2=t^3-t-1
\]
over $\FF_3$ as in \cite[Example~7.1]{Gre22}, and take $n=2$. Put $\eta:=\ell(y)$ and $z:=y\otimes1-1\otimes\eta$. 
Using the explicit expressions for $g_1$ and $g_2$ in \cite[Example~7.1]{Gre22} together with the Weierstrass equation, we obtain
\[
    g_1\equiv1\otimes\left(-\frac{\eta^2+1}{\eta}\right)+(1\otimes\eta)x,\qquad
    g_2\equiv\left(1\otimes\frac{\eta^2}{\eta^2+1}\right)x
    \pmod{x^2(A_L)_{J_L}}.
\]
Consequently, we obtain
\[
    B=
    \begin{pmatrix}
        -\dfrac{\eta^2+1}{\eta}&\eta\\
        0&\dfrac{\eta^2}{\eta^2+1}
    \end{pmatrix},
    \qquad
    B^{-1}=
    \begin{pmatrix}
        -\dfrac{\eta}{\eta^2+1}&1\\
        0&\dfrac{\eta^2+1}{\eta^2}
    \end{pmatrix}.
\]
On the other hand, by \cite[Example~7.1]{Gre22}, the action of $t$ in the coordinates $\kappa_{\ww{g}}$ is given by
\[
    [\rho_t^{\otimes2}]_{\kappa_{\ww{g}}}
    =
    \begin{pmatrix}
        \theta&-\dfrac{(\eta^2+1)^2}{\eta^3}\\
        0&\theta
    \end{pmatrix}
    +
    \begin{pmatrix}
        1&0\\
        -\dfrac{\eta^3(\eta^4-\eta^2-1)}{(\eta^2+1)^3}&1
    \end{pmatrix}\tau.
\]
Applying \eqref{eq:explicit-A-action}, we obtain
\[
    [\rho_t^{\otimes2}]_{\kappa_2}
    =
    \begin{pmatrix}
        \theta&1\\
        0&\theta
    \end{pmatrix}
    +
    \begin{pmatrix}
        \eta^4+1+\eta^{-2}&-\eta^4\\
        \eta^4+1-\eta^{-2}&-\eta^4
    \end{pmatrix}\tau.
\]
The matrix $[\rho_y^{\otimes2}]_{\kappa_2}$ can also be computed explicitly by combining the formulas in \cite[Prop.~4.2]{Gre22} with \eqref{eq:explicit-A-action}.
\end{ex}

We give another example in which $X$ has genus two.
\begin{ex}\label{ex:hyperelliptic}
    Suppose that $X$ is the hyperelliptic curve of genus two
    over $\FF_2$ given by
    \[
        y^2+y=t^5+t^3+1
    \]
    with $\infty$ being the point at infinity.
    We take $L=K$ and put
    $\eta:=\ell(y)$. Since $A$ has class number one and $\infty$
    is $\FF_2$-rational, there exists a unique sign-normalized
    Drinfeld $A$-module $\rho$ of rank one, which is defined over $K$. Put $X_K:=X\times_{\FF_2}\Spec K$ and $U:=\Spec A_K$.
    For simplicity, throughout this example we write $t,y$ for
    $t\otimes1,y\otimes1$ and $\theta,\eta$ for
    $1\otimes\theta,1\otimes\eta$, respectively.
    By \cite[\S2.3(d)]{Thakur1993}, the shtuka function
    associated with $\rho$ is given by
    \[
    f = \frac{(t+\theta)(\theta^4+\theta^3+\theta^2(t+1))+(y+\eta)}{(t+\theta)(t+\theta^2+1)}.
    \]
    Its divisor is given by
    \[
        \operatorname{div}(f)=V^{(1)}-V+(\xi)-(\infty),
    \]
    where
    \[
        V=(\theta,\eta+1)+(\theta^2+1,\eta^2+\theta^4).
    \]
    As in the preceding example, we have an isomorphism
    \[
        M_\rho^{\otimes2}\simeq\Gamma(U,\Ocal_{X_K}(2V)),
    \]
    under which $m^{\otimes2}$ corresponds to the constant
    function $1$ and the $\tau$-action is given by
    $g\mapsto f^2g^{(1)}$.
    Put
    \[
        b_1:=f^2+t+\theta^4,\qquad
        b_2:=(t+\theta)b_1+\theta^4+\theta^2.
    \]
    A direct computation shows that $\ord_\infty(b_1)=2$
    and $\ord_\infty(b_2)=1$. Since $\ord_\infty(f)=-1$,
    it follows from the Riemann--Roch theorem that
    $\ww{b}:=(b_1,b_2)$ is a $K\{\tau\}$-basis of
    $\Gamma(U,\Ocal_{X_K}(2V))$.
    Expressing $tb_1$ and $tb_2$ in terms of the $K\{\tau\}$-basis $\ww{b}$, we obtain
    \[
    [\rho^{\otimes 2}_t]_{\kappa_{\ww{b}}} = \begin{pmatrix}
        \dfrac{\theta^5 + \theta^4 + \theta^3 +\theta}{\theta^4+\theta^2} & \dfrac{\theta^4+\theta^2+1}{\theta^4+\theta^2} \\
        1 & \dfrac{\theta^5 + \theta^4 + \theta^3 +\theta}{\theta^4+\theta^2}
    \end{pmatrix}
    + \begin{pmatrix}
        \dfrac{1}{\theta^4+\theta^2} & 0 \\
        \dfrac{\theta^8+\theta}{\theta^4+\theta^2} & 1
    \end{pmatrix} \tau.
    \]
    On the other hand, since $f$ is regular at $\xi$, we have
    \[
    b_1 \equiv \theta^4 + \theta + x,\qquad b_2 \equiv \theta^4 + \theta^2 + (\theta^4 + \theta)x \pmod{x^2 (A_K)_{J_K}}.
    \]
    Thus, we obtain
    \[
    B = \begin{pmatrix}
        \theta^4 + \theta & 1 \\
        \theta^4 + \theta^2 & \theta^4+\theta
    \end{pmatrix},\qquad
    B^{-1} = \frac{1}{(\theta^4 + \theta^2)^2}B.
    \]
    Taking $\kappa_2=B^{-1}\circ\kappa_{\ww{b}}$ as above, we obtain
    \[
    [\rho^{\otimes 2}_t]_{\kappa_2} = B^{-1} [\rho^{\otimes 2}_t]_{\kappa_{\ww{b}}} B = \begin{pmatrix}
        \theta &1 \\
        0 & \theta
    \end{pmatrix}
    +\begin{pmatrix}
        \theta^4 + \theta^2 & 1 \\
        1 + (\theta^4 + \theta^2)(\theta^4 + \theta + 1) & \theta^4 + \theta + \dfrac{1}{\theta^4 +\theta^2}
    \end{pmatrix}\tau.
    \]
    The matrix $[\rho^{\otimes 2}_y]_{\kappa_2}$ can also be computed explicitly in a similar manner.
\end{ex}

We next give explicit formulas for the special function $g_{\pi_0}$ introduced in \S\ref{sec:transcendence}. Put $r:=[K:F]$. Recall that $\rho|_R$ is a Drinfeld $R$-module of rank $r$ with $\Exp_{\rho|_R}=\Exp_\rho$. In the fixed coordinate $\kappa_\rho$, the exponential map is represented by the power series
\[
    \Exp_{\rho,\kappa_\rho}(z)=\sum_{k=0}^{\infty}e_kz^{q^k},\qquad e_0=1.
\]
For every $\pi\in d\kappa_\rho(\Lambda_\rho)$, we define the \textit{Anderson generating function} for $\rho|_R$ associated with $\pi$ in the coordinate $\kappa_\rho$ by
\[
    \Gcal_\pi(t):=\sum_{j=0}^{\infty}t^j\otimes\Exp_{\rho,\kappa_\rho}\left(\frac{\pi}{\theta^{j+1}}\right)
    =\sum_{k=0}^{\infty}\frac{1\otimes(e_k\pi^{q^k})}{1\otimes\theta^{q^k}-t\otimes1}
    \in\TT_R,
\]
where the second equality follows from \cite[\S4]{Pel08} (see also \cite[Prop. 3.2]{EGP14}). Furthermore, the above expansion gives a meromorphic continuation of $\Gcal_\pi(t)$ to $(\Spec R_{\CC_\infty})^{\mathrm{rig}}$, which we pull back to $\Xcal$ via the morphism induced by $R\inj A$. Moreover, we have
\begin{equation}\label{eq:explicit-generating-residue}
    \Res_\xi(\Gcal_\pi(t)\,dt)=-\pi.
\end{equation}

We choose an $R$-basis $a_1,\ldots,a_r$ of $A$ with trace-dual basis $a_1^*,\ldots,a_r^*\in\dfk_{A/R}^{-1}$, so that
\[
    \Tr_{K/F}(a_i a_j^*)=\delta_{ij}.
\]
We then express the special function $g_{\pi_0}$ in terms of Anderson generating functions by using the construction of Gazda and Maurischat \cite{GM21,GM24} and the properties of trace-dual bases. A similar argument and formula can be found in \cite[\S4.1 and \S4.4]{HYY26}.
\begin{prop}[{cf. \cite[Lem. 5.7]{GM24}}]\label{prop:explicit-special-function}
With the above notation, we have
\[
    h_{\lambda_0}=-\sum_{i=1}^r\sum_{j=0}^{\infty}a_it^j\otimes\Exp_\rho\left(\frac{\ell(a_i^*)\lambda_0}{\theta^{j+1}}\right).
\]
In particular, in the fixed coordinate $\kappa_\rho$, we have
\begin{equation}\label{eq:explicit-special-function-series}
    g_{\pi_0}=-\sum_{i=1}^r(a_i\otimes1)\Gcal_{\ell(a_i^*)\pi_0}(t)
    =\sum_{k=0}^{\infty}\frac{(1\otimes(e_k\pi_0^{q^k}))S_k}{t\otimes1-1\otimes\theta^{q^k}},
\end{equation}
where $S_k:=\sum_{i=1}^r a_i\otimes\ell(a_i^*)^{q^k}\in A_L$ for every $k\geq0$.
\end{prop}
\begin{proof}
Since $\lambda_0\in\dfk_{A/R}\Lambda_\rho$ and $a_i^*\in\dfk_{A/R}^{-1}$, we have $\ell(a_i^*)\lambda_0\in\Lambda_\rho$. Consider the element
\[
    w:=\sum_{i=1}^r a_i\otimes\ell(a_i^*)\lambda_0\in A\otimes_R\Lambda_\rho.
\]
For every $a\in A$, write
\[
    aa_i=\sum_{j=1}^r c_{ji}a_j,\qquad c_{ji}\in R.
\]
By the definition of the trace-dual basis, we have
\[
    \Tr_{K/F}(a_i aa_j^*)=\Tr_{K/F}((aa_i)a_j^*)=c_{ji},
\]
and hence $aa_j^*=\sum_{i=1}^r c_{ji}a_i^*$. It follows that
\[
    \begin{aligned}
        (a\otimes1)w
        =\sum_{i,j=1}^r c_{ji}a_j\otimes\ell(a_i^*)\lambda_0
        =\sum_{j=1}^r a_j\otimes\ell(aa_j^*)\lambda_0
        =(1\otimes\partial\rho_a)w.
    \end{aligned}
\] Moreover, its image under the multiplication map
\[
    \mu:A\otimes_R\Lambda_\rho\longrightarrow\Lambda_\rho,\qquad a\otimes\lambda\longmapsto\ell(a)\lambda
\]
is precisely $\lambda_0$, since $\sum_{i=1}^r a_i a_i^*=1$.

On the other hand, recall from the construction of $\delta_t$ in \cite[Lem.~3.8 and Thm.~3.11]{GM21} that $\mu$ restricts to an isomorphism
\[
    \mu:\left\{v\in A\otimes_R\Lambda_\rho:(a\otimes1)v=(1\otimes\partial\rho_a)v\text{ for every }a\in A\right\}\isoto\dfk_{A/R}\Lambda_\rho,
\]
and that, with our sign convention, $\delta_t=-\widetilde{\delta}_t\circ\mu^{-1}$, where
\[
    \widetilde{\delta}_t:A\otimes_R\Lambda_\rho\longrightarrow\widehat\rho_A,\qquad a\otimes\lambda\longmapsto\sum_{j=0}^{\infty}at^j\otimes\Exp_\rho\left(\frac{\lambda}{\theta^{j+1}}\right).
\]
Since $\mu(w)=\lambda_0$, we obtain
\[
    h_{\lambda_0}=\delta_t(\lambda_0)=-\widetilde{\delta}_t(w),
\]
which gives the asserted formula for $h_{\lambda_0}$. Applying $1\otimes\kappa_\rho$ and using the definition of $\Gcal_\pi(t)$, we obtain the first equality in \eqref{eq:explicit-special-function-series}. The second equality follows immediately.
\end{proof}

We now express the values of the hyperderivatives of $G_{\pi_0}=xg_{\pi_0}$ in terms of the coefficients of the exponential series of $\rho$.

\begin{prop}\label{prop:explicit-hyperderivatives}
For every $N\geq1$, we have
\[
    \alpha_N=\pi_0\partial_x^{(N)}S_0(\xi)+\sum_{k=1}^{\infty}e_k\pi_0^{q^k}\sum_{j=0}^{N-1}\frac{(-1)^{N-1-j}\partial_x^{(j)}S_k(\xi)}{(\theta-\theta^{q^k})^{N-j}}.
\]
\end{prop}
\begin{proof}
Multiplying both sides of \eqref{eq:explicit-special-function-series} by $x$, we obtain
\[
    G_{\pi_0}=(1\otimes\pi_0)S_0+\sum_{k=1}^{\infty}\frac{(1\otimes(e_k\pi_0^{q^k}))xS_k}{x+1\otimes(\theta-\theta^{q^k})}.
\]
We regard the above identity in $\widehat{\Ocal}_{\Xcal,\xi}$. For every $k\geq1$, we have
\[
    \frac{x}{x+1\otimes(\theta-\theta^{q^k})}
    =\sum_{i=1}^{\infty}\frac{(-1)^{i-1}x^i}{1\otimes((\theta-\theta^{q^k})^i)}.
\]
The desired formula follows from the product rule for hyperderivatives.
\end{proof}

In particular, we see that the field $\Hcal_N(\rho)$ is generated over $\ov K$ by $\pi_0$ and the series
\[
    \sum_{k=1}^{\infty}e_k\pi_0^{q^k}\sum_{j=0}^{i-1}\frac{(-1)^{i-1-j}\partial_x^{(j)}S_k(\xi)}{(\theta-\theta^{q^k})^{i-j}},\qquad 1\leq i\leq N.
\]
Combining Proposition~\ref{prop:explicit-hyperderivatives} with \eqref{eq:period-hyperderivatives}, we also obtain explicit expressions for the period coordinates of $\rho^{\otimes n}$. More precisely, for every $1\leq j\leq n$, we have
\begin{equation}\label{eq:explicit-period-coordinates}
    \lambda_{0,j}^{\otimes n}=\sum_{\substack{i_1+\cdots+i_n=n-j\\i_1,\ldots,i_n\geq0}}\alpha_{i_1}\cdots\alpha_{i_n}.
\end{equation}

\begin{ex}\label{ex:2}
We return to the setting of Example~\ref{ex:elliptic-coordinates}. Put $\eta:=\ell(y)$ and  $\Delta:=2\eta+a_1\theta+a_3$. In this case, $\dfk_{A/R}=(2y+a_1t+a_3)A$, and the $R$-basis $1,y$ of $A$ has trace-dual basis
\[
    \frac{y+a_1t+a_3}{2y+a_1t+a_3},\qquad\frac{1}{2y+a_1t+a_3}.
\]
Let $\lambda\in\Lambda_\rho$ be a nonzero period and take $\lambda_0:=\Delta\lambda$ and $\pi:=[\lambda]_{\kappa_\rho}$, so that $\pi_0=\Delta\pi$. By Proposition~\ref{prop:explicit-special-function}, we obtain
\[
    g_{\pi_0}
    =-\Gcal_{(\eta+a_1\theta+a_3)\pi}(t)-(y\otimes1)\Gcal_\pi(t)
    =\sum_{k=0}^{\infty}
    \frac{(1\otimes(e_k\pi^{q^k}))(y\otimes1+1\otimes(\eta+a_1\theta+a_3)^{q^k})}
    {t\otimes1-1\otimes\theta^{q^k}}.
\]
Since $\Gcal_{\theta\pi}(t)=(t\otimes1)\Gcal_\pi(t)$, we may also write
\[
    g_{\pi_0}=-\left(\Gcal_{\eta\pi}(t)+((y+a_1t+a_3)\otimes1)\Gcal_\pi(t)\right).
\]
Thus, up to a sign, we recover the elliptic curve Anderson generating function of Green and Papanikolas (see \cite[(57), Prop.~4.4]{GP17}). The factor $\Delta$ in $\pi_0=\Delta\pi$ accounts for the difference between $dt$ and the invariant differential $dt/(2y+a_1t+a_3)$ used in \cite{Gre22}. With the above expression for $g_{\pi_0}$, one can explicitly compute the hyperderivative fields and the period fields of the tensor powers of $\rho$ using Proposition~\ref{prop:explicit-hyperderivatives}, \eqref{eq:explicit-period-coordinates} and Corollary~\ref{cor:main-cor}.
\end{ex}

\end{document}